\documentclass{article}

\usepackage[a4paper, lmargin=2cm, rmargin=4cm]{geometry}

\usepackage{amsmath}
\usepackage
  [colorlinks=true
  ,linkcolor=blue
  ,urlcolor=black
  ,bookmarksopen=true
  ,citecolor=purple]{hyperref}
\usepackage{amssymb}
\usepackage{amsthm}
\usepackage{cleveref}
\usepackage{common}
\usepackage{common-sym} 

\usepackage{mathpartir}
\usepackage{todonotes}
\usetikzlibrary{decorations.markings}
\usetikzlibrary{decorations.pathmorphing, shapes, decorations}
\usepackage{enumitem}

\pgfqkeys{/codi/arrows}{
≈>/.style={
  /tikz/commutative diagrams/rightsquigarrow
}
}

\newcommand\Sk[1][]{{\ifx&#1& \mathrm{Sk} \else #1\mhyphen\mathrm{Sk} \fi}}
\newcommand\Th[1][]{{\ifx&#1& \mathrm{Th} \else #1\mhyphen\mathrm{Th} \fi}}
\newcommand\RealSk[1][]{{\ifx&#1& \mathrm{RealSk} \else #1\mhyphen\mathrm{RealSk} \fi}}
\renewcommand\Cat[1][]{{\ifx&#1&\mathrm{Cat} \else #1\mhyphen\mathrm{Cat} \fi}}
\newcommand\Mod{{\mathrm{Mod}}}

\newcommand\Nat{{\mathrm{Nat}}}

\newcommand\Cones{{\mathrm{Cones}}}
\newcommand\Col{{\mathrm{Col}}}
\newcommand\MCol{{\mathrm{MCol}}}

\newcommand\res{\mathrm{res}}
\newcommand\cVo{{\cV_{\!o}}}

\newcommand\Diag{{\mathrm{Diag}}}
\newcommand\Iso{{\mathrm{Iso}}}
\newcommand\MCones{{\mathrm{MCones}}}

\newcommand\ttcone{\mathtt{cone}}
\newcommand\ttCone{\mathtt{Cone}}
\newcommand\ttres{\mathtt{res}}
\newcommand\ttRes{\mathtt{Res}}

\newcommand\ttiso{\mathtt{iso}}
\newcommand\ttIso{\mathtt{Iso}}
\newcommand\llp[1]{{{}^\pitchfork#1}}
\newcommand\rlp[1]{{#1^\pitchfork}}

\makeatletter

\def\rightarrowfill@script{%
    \arrowfill@{\scriptstyle\relbar}{\scriptstyle\relbar}{\scriptstyle\rightarrow}}

\newcommand*\xrightrightarrows[2][]{\mathrel{%
  \raise.6ex\hbox{%
    $\ext@arrow 0359\rightarrowfill@script{\phantom{#1}}{#2}$}%
  \setbox0=\hbox{%
    $\ext@arrow 0359\rightarrowfill@script{#1}{\phantom{#2}}$}%
  \kern-\wd0 \lower.2ex\box0}}

\makeatother

\tikzset{mid vert/.style={/utils/exec=\tikzset{every node/.append style={outer sep=0.8ex}},
postaction=decorate,decoration={markings,
mark=at position 0.5 with {\draw[-] (0,#1) -- (0,-#1);}}},
mid vert/.default=0.75ex}

\tikzset{sim/.style={sloped, auto,
      edge node={node[every edge quotes][/velos/install quote
        handler,"\sim", anchor=south, outer sep=-.15em]}
    },
  }

\newcommand\loose{\rightsquigarrow}

\newcommand\esool{\leftsquigarrow}
\newcommand\xesool[1]{\overset{#1}{\leftsquigarrow}}

\author{Jonathan Osser\footnote{The author acknowledges the support of Masaryk University under the grant
MUNI/A/1648/2025.} \\
\small{Department of Mathematics and Statistics, Masaryk University,} \\
\small{Kotla\v{r}sk\'a 2, Brno 61137, Czech Republic}}
\title{Sketches, Theories, and the Small Object Argument}
\begin{document}

\renewcommand\Im{\mathrm{Im}}

\maketitle

\begin{abstract}
  We present a new approach to the completion of enriched limit sketches, making use of Quillen's
  small object argument to construct a weak factorisation system on the category of enriched sketches
  whose injectives are precisely enriched limit theories. To show the flexibility of our approach,
  we use it to further prove enriched generalisations of two related completion theorems for sketches:
  the existence of realisations for limit sketches and the existence of completions for mixed limit-colimit
  sketches. Moreover, we show that under certain conditions, our completion theorem for enriched limit
  sketches extends to enhanced 2-sketches (as introduced by Arkor, Bourke, and Ko) with their enhanced
  2-categories of models and \emph{weak} homomorphisms. None of these generalisation follow obviously
  from an earlier approach for the existence of completion of enriched limit sketches due to Kelly.
\end{abstract}

\section{Introduction}
Sketches were introduced by Ehresmann in \cite{ehresmann1968} as a categorical presentation of structures
specified in terms of diagrams. A great advantage of sketches over traditional syntactic presentations of
various structures, and a large motivation for their introduction, is that they immediately facilitate
the study of their models in categories other than the category of sets. Formally, a sketch \(S\)
consists of a small category\footnote{In \cite{ehresmann1968} sketches were defined
  in terms of \emph{neocategories} (see \cite{ehresmann1968,bastiani1972}) rather than categories, which are
  essentially graphs with a partial composition operation. This allows for completely finite specifications of
  sketches. However, in the enriched context it is more convenient to work with their freely generated categories
  directly, and the theory itself works out essentially the same. The presentation of sketches in terms of
categories rather than graphs or neocategories is also used by Kelly in \cite{kelly1982}.} equipped with a
set of cones and a set of cocones, and a model of \(S\) taken in some category \(A\) is a functor \(S \to A\)
which maps the cones to limiting cones and cocones to colimiting cocones, thereby ``realising''  them.
For example, a topological group can be recovered simply as a model of the sketch of groups taken in the
category of topological spaces.

A prior categorical approach to algebraic structures was introduced by Lawvere in his 1963 thesis
\cite{lawvere1963,lawvere2004}. According to Lawvere's approach, algebraic theories are simply cartesian
categories generated by a single object, in the sense that every object is a finite power of one specified
object, a model of a Lawvere theory in a cartesian category is a cartesian functor, and a homomorphism of
models is simply a natural transformation. This can be further generalised by replacing cartesian categories
with \(\fL\)-complete categories for some class \(\fL\) of categories. For example, taking \(\fL\) to be
the class of finite categories, \(\fL\)-theories are finitely complete categories and their models are
finite-limit preserving functors. These are dual to locally finitely presentable categories by way of
Gabriel-Ulmer duality \cite{gabriel1971}, and are furthermore equivalent to the essentially algebraic
theories of Freyd \cite{freyd1972}.

Compared to sketches, theories are in a sense more \emph{canonical}, and notions such as translations
between theories fall out naturally---being merely functors preserving the relevant limits. On the other
hand, they are almost always infinite, and their construction can be non-trivial, depending on the sorts
of structures one has in mind. In this sketches have an advantage: they can be constructed using entirely
finitary (or, depending on how they're defined, even finite) means. Note that any theory induces a sketch
with the same models by simply taking the set of cones to consist of all limiting cones. The ability to go
the other way, turning sketches into theories in a way that preserves models (in sufficiently complete
categories) would therefore allow one to choose the most convenient representation depending on context.
In the classical setting, this was proven possible by Bastiani and Ehresmann in \cite[§4]{bastiani1972}.
Concretely, they show that for any fixed sets of categories \(\fL\) and \(\fC\), any \(\fL\)-limit
\(\fC\)-colimit sketch (meaning a sketch whose cones are over diagrams indexed by categories in \(\fL\)
and cocones are over diagrams indexed by categories in \(\fC\)) can be completed to an \(\fL\)-limit
\(\fC\)-colimit theory with the same models in \(\cL\)-complete \(\fC\)-cocomplete categories. The case where
there are only cones, but no cocones, was generalised by Kelly in \cite{kelly1982} to the enriched setting. He
showed that for a fixed set of weights \(\fL\), enriched \(\fL\)-limit sketches can be completed to enriched
\(\fL\)-limit theories with the same models in \(\fL\)-complete categories, assuming the base of enrichment
is sufficiently nice.

However, Kelly's proof \cite[{§6.4}]{kelly1982} for the existence of the completion of a sketch relies heavily
on specific features of enriched functor categories, in particular making great use of pointwise right Kan
extensions. This makes the proof considerably more rigid; for example, it is generally unclear how Kelly's
proof would extend to e.g. support enriched limit-colimit sketches or alternate homomorphisms of models
--- such as pseudonatural, rather than strictly 2-natural, transformations, as is common in 2-categorical
approaches to sketches and algebraic theories.

In this paper we present a new approach to completing enriched limit sketches to enriched limit theories,
applying Quillen's small object argument to construct a weak factorisation system on the 1-category of enriched
sketches whose injective objects are precisely the enriched limit theories. Using this approach, we both
recover Kelly's original result \cite[§6.4]{kelly1982}, as well as several other enriched generalisations
of the various completions of sketches given in \cite{bastiani1972}. In particular, we show that slight
variations on the generators for the weak factorisation system naturally produce the realisations sketches
(by forcing only the marked cones to becoming limiting, without necessarily adding more limiting cones)
and extend to enriched sketches containing both limits and colimits. Furthermore, we use our approach to
resolve an open problem of \cite{arkor2024}: We show that for any enhanced limit 2-sketch \(\cC\), the
completion of \(\cC\) to an enhanced limit 2-theory has (up to equivalence) the same enhanced 2-category
of models and \emph{weak} homomorphisms as \(\cC\), subject to some conditions on the weights involved.

The inspiration for our approach comes from Makkai's papers \cite{makkai1997,makkai1997a, makkai1997b}, which
define a generalised notion of sketch, wherein the axioms are specified in terms of injectivity. Makkai shows
that the sketches of Ehresmann \cite{ehresmann1968} can be recovered in his framework, using injectivity to
specify that marked cones become limiting, much like our weak factorisation system (see \Cref{prop:theory is
injective sketch}). Furthermore, our approach can in a sense be seen as factoring (and then generalising)
Bastiani's and Ehresmann's original proofs on the completions of sketches through the small object argument;
indeed, the factorisations given by the small object argument mirror the transfinite constructions of Bastiani
and Ehresmann.

Finally, it is important to note that there is previous work in similar directions in the unenriched setting.
A recent preprint \cite{taylor2026} constructs the universal realisation of a limit sketch, which is a special
case of our \Cref{thm:realisation} where the base of enrichment is \(\Set\). Rather than constructing a
factorisation system on the category of limit sketches, however, the author of \cite{taylor2026} constructs
a factorisation system on the over-categories \(E/\Cat\) for \(E\) the underlying category of a limit sketch.
Another relevant paper is that of \cite{bidlingmaier2021}, which constructs a model structure on a category of
LCC sketches whose fibrant objects are small locally cartesian closed categories. The goal of \text{op. cit.}
is different from ours, however; rather than using the model structure to complete any LCC sketch into a
locally cartesian closed category, their aim is to study the \((2,1)\)-category of locally cartesian closed
categories using their model structure, so as to provide model for dependent type theory therein.

\subsection{Structure of the paper}
In \Cref{sec:prelims} we review some of the basic theory used in the paper, starting with weak factorisation
systems and Quillen's small object argument, followed by some basic properties of weighted cones and limits,
and ending with the notions of enriched sketches and theories. 

\Cref{sec:completing sketches} contains the construction of the weak factorisation system on the category of
enriched sketches, and several nice properties thereof, culminating in the proof of the completion theorem
(\Cref{thm:completion of sketches}).

Finally, in \Cref{sec:extensions} we show the flexibility of our approach by giving three generalisations:
\begin{itemize}
  \item We show how restricting the class of generators for the weak factorisation system naturally produces
    the realisation of enriched sketches, see \Cref{thm:realisation}.
  \item We show how the proof of \Cref{thm:completion of sketches} naturally extends to support colimits as
    well as limits with very minor additions, see \Cref{thm:colimit completion}.
  \item We show how our approach can deal with alternate homomorphisms of models. In the context of enhanced
    2-categories, we show that under certain conditions on the weights, the completion produced by
    \Cref{thm:completion of sketches} also has the same completion property relative to the enhanced
    2-category of models and \emph{weak homomorphisms}, see \Cref{thm:enhanced completion}.
\end{itemize}
It is especially unclear how Kelly's original proof regarding the existence of completions could be adapted
to recover the latter two results.

\section{Preliminaries}\label{sec:prelims}
This section is dedicated to reviewing some basic facts about weak factorisation systems, including Quillen's
small object argument, as well as weighted limits in enriched category theory and the corresponding notions
of sketches and theories. These notions will be fundamental to our proof that any enriched limit sketch can
be completed to an enriched limit theory.

\begin{remark}
 Throughout the paper we will assume some working knowledge of locally presentable categories and basic enriched
 category theory. For a book on locally presentable categories, we recommend \cite{adamek1994}, and for a
 complete work on enriched category, see \cite{kelly1982}
\end{remark}
\subsection{Injectivity, orthogonality, and weak factorisation systems}\label{sec:weak factorisation systems}
We will quickly review the notions of injectivity and orthogonality, Quillen's small object argument, and
how to capture orthogonality against a map in terms of injectivity. Throughout this section, we fix a locally
presentable category \(\cC\).

\begin{definition}
  We say that a morphism \(f : X \to Y\) has the \emph{left lifting property} with respect a morphism
  \(g : A \to B\), and that \(g\) has the \emph{right lifting property}, or is \emph{injective}, with respect
  to \(f\), if every square in \(\cC\) as below, called a lifting problem for \(f\) and \(g\), a diagonal
  filler making both obvious triangles commute.
  \[\begin{codi}
      \obj {X & A \\ Y & B \\};
      \mor[swap] X f:-> Y -> B;
      \mor X -> A g:-> B;
      \mor Y \exists:->,dashed A;
    \end{codi}\]

    If this filler is furthermore always unique, we say that \(f\) is has the \emph{unique left lifting
    property} with respect to, or is \emph{left orthogonal} to, \(g\) and that symmetrically that \(g\)
    has the \emph{unique right lifting property} with respect to, or is \emph{right orthogonal} to, \(f\).
\end{definition}
\begin{notation}
  When \(f\) has the left lifting property against \(g\), we write \(f \pitchfork g\). Furthermore, we write
  \(\rlp f\) and \(\llp\!g\) for the class of morphisms with the right lifting property with respect to 
  \(f\) and the class of morphisms with the left lifting property with respect to \(g\) respectively. We
  also extend this notation to sets of morphisms \(I\), writing e.g. \(\rlp I\) for the class
  \[\rlp I = \set{g \given f \pitchfork g\,\forall f \in I }.\]
\end{notation}

When \(f\) has the left lifting property against the unique map \(A \to \bone\) into the terminal object for
some object \(A\), we say that the object \(A\) is injective to \(f\). Another useful characterisation
of injectivity, which we will use to avoid complex constructions of objects and morphisms, is the following:
\begin{proposition}\label{prop:injective object surjective}
  A morphism \(g : A \to B\) is injective to \(f : X \to Y\) if and only if the square
  \[\begin{codi}[tetragonal=base 7em height 4.5em]
    \obj {
      |(tl)| \cC(Y,A) & |(tr)| \cC(X, A) \\
      |(bl)| \cC(Y,B) & |(br)| \cC(X, B) \\
    };
    \mor tl {{\cC(f,A)}}:-> tr {{\cC(X,g)}}:-> br;
    \mor[swap] tl {{\cC(Y,g)}}:-> bl {{\cC(f,B)}}:-> br;
  \end{codi}
  \]
  is a weak pullback square. Furthermore, \(g\) is right-orthogonal to \(f\) if and only if it is a
  proper pullback square.

  Similarly, an object \(A\) is injective to a morphism \(f : X \to Y\) if and only if the function
  \[\cC(f,A) : \cC(Y,A) \to \cC(X,A)\]
  is surjective. Furthermore, \(A\) is right-orthogonal to \(f\) if and only if the above function is
  bijective.
\end{proposition}

With the definition of injectivity at hand, we can now define weak factorisation systems.
\begin{definition}
  A weak factorisation system on \(\cC\) consists of a pair of classes \((\cL,\cR)\) such that \(\cL = \llp \cR\)
  and \(\cR = \rlp \cL\), and such that any morphism \(f : X \to Y\) in \(\cC\) factors as 
  \[\begin{codi}
    \obj {X & E & Y \\};
    \mor:[bend left] X f:-> Y;
    \mor[swap] X {{l \in \cL}}:-> E {{r \in \cR}}:-> Y;
  \end{codi}\]
\end{definition}
The main tool we will use for constructing weak factorisation systems is the small object argument:
\begin{theorem}[{The small object argument \cite[§2.3.5]{quillen1967} \cite[Theorem 2.1.14]{hovey2007}}]
  \label{prop:small object argument}
  Let \(\cC\) be a locally presentable category and \(I \subseteq \cC^\to\) a set of morphisms in \(\cC\). Then
  there exists a weak factorisation system \((\cL,\cR)\) on \(\cC\) such that \(I \subseteq \cL\) and
  \(\cR = \rlp\! I\).
\end{theorem}
Commonly ``the small object argument'' is rather to the proof technique used in showing that the above result
is true. The basic idea that, for any map \(f : X \to Y \in  \cC\), one constructs its factorisation as a
transfinite composite, where at each successor stage one uses pushouts to add lifts to each morphism in \(I\).
While each stage will generally not be \(I\)-injective, the transfinite composite will be. This method can be
compared to the proofs of \cite{bastiani1972} showing the existence of completions and realisations of sketches,
which also rely on transfinite colimits. There maps into the marked cone are added at each successor stage.

\begin{remark}
  The form of the small object argument presented here differs from the presentation in both sources due to
  the fact that we assume \(\cC\) to be locally presentable. When this is the case, the smallness condition
  on the set of maps is always satisfied.
\end{remark}

\begin{notation}
  Let \((\cL,\cR)\) be a weak factorisation system on a category \(\cC\) with a terminal object. We say that a
  morphism \(f : X \to Y\) is injective (leaving the WFS implicit when clear from context) when \(f \in \cR\),
  and we call an object \(X \in \cC\) injective when the terminal map \(X \to 1\) is injective.
\end{notation}

Finally, we will sometimes want the unique right lifting property against some, but not all, maps, rather than
the mere existence afforded by injectivity, for example in recovering the unique existence aspect of the
universal property of limits. For these purposes, the following proposition is quite useful, as it tells
us what to add to our generating class for the WFS to have the injectives be right-orthogonal some
specified maps.
\begin{proposition}\label{prop:orthogonality from two injectivity}
  Let \(f : X \to Y\) be given, and define \(\nabla(f) : \nabla(Y) \to Y\) to be the map induced by the pushout
  of \(f\) along itself (if it exists):
  \[\begin{codi}
      \obj {X & Y \\ |(Y')| Y & \nabla(Y) \\};
      \mor X f:-> Y q:-> (nabla Y);
      \mor[swap] X f:-> Y' p:-> (nabla Y);
      \obj at ($(X)!0.8!(nabla Y)$){\ulcorner};
      \obj [below right=2em of nabla Y,name=Y'']{Y};
      \mor[swap] (nabla Y) \nabla(f):->,dashed Y'';
      \mor Y 1_Y:[->,bend left=3em] Y'';
      \mor[swap] Y' 1_Y:[->,bend right=3em] Y'';
    \end{codi}\]

  Then the following are equivalent for any morphism \(g : A \to B\) in \(\cC\):
  \begin{enumerate}[label=(\arabic*)]
    \item \(g\) is right orthogonal to \(f\),
    \item \(g\) is right orthogonal to both \(f\) and \(\nabla(f)\),
    \item \(g\) has the right lifting property against both \(f\) and \(\nabla(f)\),
  \end{enumerate}
\end{proposition}
\begin{proof}
  For \((1) \implies (2)\), suppose that \(g\) is right orthogonal to \(f\). We must show that it is further
  right-orthogonal against \(\nabla(f)\), so suppose we are given a lifting problem as in the inner
  square:
  \[\begin{codi}
      \obj {X & \nabla(Y) & A \\  & Y & B \\};
      \mor (nabla Y) k:-> A g:-> B;
      \mor[swap] (nabla Y) \nabla(f):-> Y l:-> B;
      \mor X pf:-> (nabla Y);
      \mor[swap] X f:[->,bend right=4.5em] Y ->,dashed A;
    \end{codi}\]
  where the left triangle commutes since \(gkpf = l\nabla(f)pf = lf\). Now note that
  \[gkp = l\nabla(f)p = l = l\nabla(f)q = gkq\qquad\text{ and }\qquad kpf = kqf,\]
  so both \(kp\) and \(kq\) are lifts for the outer square. Since \(f \perp g\), we conclude that
  \(kp = kq\). By the universal property of \(\nabla(Y)\), we then have that \(k = kp\nabla(f)\), since
  \(kp = kp\nabla(f)p\) and \(kq = kp\nabla(f)q = kp\). In particular, we see that \(kp\) is a lift.
  For uniqueness of the lift, either note that \(\nabla(f)\) is epic, so this lift must be unique or compute
  for any lift \(h\):
  \[h = h\nabla(f)p = kp.\]

  Clearly \((2) \implies (3)\), since orthogonality implies injectivity.

  For \((3) \implies (1)\), suppose that we are given a lifting problem
  \[\begin{codi}
      \obj {X & A \\ Y & B \\};
      \mor X k:-> A g:-> B;
      \mor[swap] X f:-> Y l:-> B;
      \mor Y \exists h:->,dashed A;
    \end{codi}\]
  Since \(g\) has the right lifting property with respect to \(f\), we know that a lift \(h\) exists, so
  all we must show is uniqueness. Thus suppose that \(h'\) is another lift. Then we have that \(hf = k = h'f\),
  and thus an induced map \(\bar h : \nabla(Y) \to A\) with \(\bar h p = h\) and \(\bar h q = h'\). Now consider
  the lifting problem
  \[\begin{codi}
      \obj {\nabla(Y) & A \\ Y & B \\};
      \mor (nabla Y) \bar h:-> A g:-> B;
      \mor[swap] (nabla Y) \nabla(f):-> Y l:-> B;
      \mor Y \exists j:->,dashed A;
    \end{codi}\]
  Since \(g\) also has the right lifting property with respect to \(\nabla(f)\), we have a lift \(j\), and so
  we can compute \(h = \bar hp = j\nabla(f)p = j\nabla(f)q = \bar h q = h'\). We conclude that \(h\) is the
unique lift for the original lifting problem.
\end{proof}

\subsection{Weighted limits}\label{sec:weighted limits}
Given that the notions of \emph{limit} sketches and theories in the enriched setting inherently hinge on the
notion of weighted limits, we will recount the definition and several properties in this section. Throughout
this section, we fix a locally presentable and symmetric
monoidal closed category \(\cVo\) with a strong generator \(\cG\).

\begin{definition}[{\cite[§3.1]{kelly1982}}]
  Let \(S\) be a \(\cV\)-category. A \emph{weight} over \(S\) is a \(\cV\)-functor \(W : S \to \cV\), and a
  \emph{\(W\)-weighted cone} over a diagram \(D : S \to A\) consists of an object \(a \in A\) and a
  \(\cV\)-natural transformation \(W \To A(a, D)\).

  Dually, a \emph{\(W\)-weighted cocone} over a diagram \(D : S^\op \to A\) consists of an object \(a \in A\)
  and a \(\cV\)-natural transformation \(W \To A(D, a)\).
\end{definition}

\begin{example}
  Let \(\cV = \Cat\) and let \(S = \set{0 \to 2 \from 1}\) be the walking span. Further define \(W : S \to \Cat\)
  by \(W(A) = W(B) = \bone\) and \(W(C) = \btwo\) on objects and by \(W(0 \to 2) = \bone \xto{0} \btwo\) and
  \(W(1 \to 2) = \bone \xto{1} \btwo\) on 1-cells, where \(\bone\) is the terminal category and
  \(\btwo = \set{0 \to 1}\) is the walking arrow. Then a \(W\)-weighted cone over a cospan \(A \xto{F}
  C \xfrom{G} B\) is an category \(X\) equipped with functors \(A \xfrom{P} X \xto{Q} B\) and a natural
  transformation \(\phi : FP \To GQ\).
\end{example}

For any weight \(W : S \to \cV\) and diagram \(D : S \to A\), let \(\Cones_{W,D}(a) \coloneq [S,\cV](W,A(a,D))\)
denote the object in \(\cV\) of \(W\)-weighted cones over \(D\) with apex \(a\). Assuming \(S\) is small,
\cite{kelly1982a} shows that this assignment extends to a \(\cV\)-functor \(\Cones_{W,D} : A^\op \to \cV\),
whose action on morphisms is given by restriction of cones. For a fixed \(a \in A\), we denote by
\(\Cones_{W,D}(a)_o\) the set of \(\cV\)-natural transformations \(W \To A(a,D)\). We will also,
for each \(a,b \in A\), denote by
\[
  \res_{a,b} : A(a,b) \to [\Cones_{W,D}(b), \Cones_{W,D}(a)]
\]
the action on morphisms of the \(\cV\)-functor \(\Cones_{W,D}\), which is \(\cV\)-natural in \(a\) and \(\cV\)-extranatural in \(b\). For a fixed cone
\(\gamma : W \To A(b,D)\) we will denote by \(\res_{\gamma,a} : A(a,b) \to
\Cones_{W,D}(a)\) the composite
\[A(a,b) \xto{\res_{a,b}} [\Cones_{W,D}(b), \Cones_{W,D}(a)]  \xto{[\gamma,\Cones_{W,D}(a)]} [I,\Cones_{W,D}(a)]
  \cong \Cones_{W,D}(a)_o\]
where we identify the cone \(\gamma\) with its corresponding morphism \(I \to \Cones_{W,D}(b)\) in \(\cV\).
This assignment is again natural in \(a\), and so we let \(\res_{\gamma} : A(-,b) \to \Cones_{W,D}(-)\) denote
the \(\cV\)-natural transformation defined by the assignment.

\begin{definition}[{\cite[§3]{borceux1975},\cite[§3.1]{kelly1982a}}]\label{def:restriction}
  Let a weight \(W : S \to \cV\) and a diagram \(D : S \to A\) be given. A \(W\)-weighted cone
  \(\lambda : W \To A(l,D)\) over \(D\) is \emph{limiting} if the restriction map
  \[\res_{\lambda,a} : A(a,l) \to \Cones_{W,D}(a)\]
  is invertible for each \(a \in \cA\).
\end{definition}

\begin{proposition}\label{prop:generators detect limits}
  Let \(\cG\) be a strong generator for \(\cVo\). Then for a weight \(W : S \to \cV\) and a diagram
  \(D : S \to A\), a cone \(\lambda : W \To A(l,D)\) is limiting if and only if for each \(G \in \cG\) and
  \(G\)-indexed cone \(\gamma \in \cVo(G, \Cones_{W,D}(a))\), there exists a unique \(G\)-indexed morphism
  \(f \in \cVo(G,A(a, l))\) such that \(\gamma = \res_{\lambda,a} \circ f\).
\end{proposition}
\begin{proof}
  By definition, \(\lambda\) is limiting if and only if for each \(a \in A\) the restriction \(\res_{\lambda,a}
  : A(a,l) \to \Cones_{W,D}(a)\) is an isomorphism. Since \(\cG\) is a strong generator, the (ordinary,
  1-categorical) representables \(\cVo(G,-)\) ranging over \(G \in \cG\) are jointly conservative, so
  \(\res_{\lambda,a}\) is an isomorphism if and only if
  \[\cVo(G,\res_{\lambda,a}) : \cVo(G,A(a,l)) \to \cVo(G,\Cones_{W,D}(a))\]
  is an isomorphism for each \(G \in \cG\). But this exactly means that for every \(\gamma \in \cVo(G,
  \Cones_{W,D}(a))\) there exists a unique map \(f \in \cVo(G, A(a, l))\) such that \(\gamma =
  \res_{\lambda,a} \circ f\).
\end{proof}

The following are a couple of straightforward results of enriched category theory that we record for later
use.
\begin{proposition}
  Let \(W : S \to \cV\) be a weight and \(D : S \to A\) a diagram. Then any \(\cV\)-functor \(F : A \to B\)
  induces a \(\cV\)-natural transformation \(F_* : \Cones_{W,D}(-) \to \Cones_{W,FD}(F-)\), which is
  given at each \(a \in A\) and \(s \in S\) by the composite
  \[\Cones_{W,D}(a) \xto{\epsilon_s} [W(s), A(a,Ds)] \xto{[W(s), F_{a,Ds}]} [W(s),B(Fa,FDs)]\]
\end{proposition}

\begin{proposition}\label{prop:functor on restriction}
  For any \(\cV\)-functor \(F : A \to B\) and cone \(\gamma : W \To A(b,D)\), the following diagram of
  \(\cV\)-natural transformations commutes:
  \[\begin{codi}[tetragonal=base 10em height 4.5em]
      \obj {|(tl)| A(-, b) & |(tr)| B(F-, Fb) \\
        |(bl)| \Cones_{W,D}(-) & |(br)| \Cones_{W,F D}(F-) \\};
      \mor tl {{F_{-,b}}}:-> tr {{\res_{F_*\gamma}}}:-> br;
      \mor[swap] tl {{\res_\gamma}}:-> bl F_*:-> br;
    \end{codi}\]
  where \(F_*\gamma\) is the cone underlying the composite \((F_*)_b \circ \gamma\), with \(\gamma\)
  considered as a map \(I \to \Cones_{W,D}(b))\) in \(\cVo\).
\end{proposition}

\subsection{Sketches and Theories}\label{sec:sketches and theories}
With the notion of weighted limits at hand, we are finally in a position to properly define sketches and
theories relative to a class of weights \(\fL\). For the remainder of the section we will fix a set \(\fL\)
of weights, and say that a cone is \(\fL\)-weighted when it is \(W\)-weighted for some weight \(W \in \fL\).

\begin{definition}[Enriched Sketches]
  A \emph{\(\cV\)-enriched \(\fL\)-limit sketch} is a tuple \((A,\cS)\) consisting of a small \(\cV\)-category
  \(A\) and a set \(\cS \subseteq \Cones_\fL(A)\) of \(\fL\)-weighted cones in \(A\), where \(\Cones_\fL(A)\)
  denotes the disjoint union
  \[\biguplus_{W \in \fL, a \in A, D : S \to A} \Cones_{W,D}(a).\]

  A morphism of sketches \(F : (A,\cS) \to (B,\cT)\) is a \(\cV\)-functor \(F : A \to B\) such that
  \(F_*\gamma \in \cT\) for each cone \(\gamma \in \cS\). We will also say that \(\phi\) is a model of
  \((A,\cS)\) inside \((B,\cT)\).

  We denote the \emph{ordinary} category of \(\fL\)-sketches and \(\fL\)-sketch morphisms by \(\Sk[\fL]\).
\end{definition}

\begin{example}
  Any (small) \(\cV\)-category \(A\) can be turned into a sketch by taking
  \[\cS = \set{\lambda : W \To A(l,D)
      \given W : S \to \cV \in \fL \text{ and } D : S \to A \text{ and }
      \lambda \text{ is a limiting cone}}\]
  to be the class of all limit cones.
\end{example}

We also have a notion of model of an \(\fL\)-sketch in any \(\cV\)-category:
\begin{definition}
  Let \(\cC = (C,\cS)\) be an \(\fL\)-sketch and \(\bD\) a (possibly large) \(\cV\)-category. A \emph{model} of
  \(\cC\) in \(\bD\) is a \(\cV\)-functor \(F : C \to \bD\) such every marked cone \(\gamma \in \cS\) is taken
  to a limiting cone \(F_*\gamma\) in \(\bD\). A homomorphism of models is a \(\cV\)-natural transformation.

  We denote by \(\Mod(\cC,\bD)\) the full sub-\(\cV\)-category of \([\cC,\bD]\) consisting of models of
  \(\cC\) in \(\bD\).
\end{definition}

\begin{definition}\label{def:realised sketches}
  A sketch \(\cC\) is \emph{realised} if every marked cone is limiting. If furthermore every diagram
  has a marked cone, and the marked cones are closed under restrictions along isomorphisms, we call
  the sketch an \emph{\(\fL\)-limit theory}. We denote the full subcategories of  \(\Sk[\fL]\) consisting
  of realised \(\fL\)-sketches and \(\fL\)-theories by \(\RealSk[\fL]\) and \(\Th[\fL]\) respectively.
\end{definition}

\begin{remark}
  Note that if \(\cC\) is an \(\fL\)-sketch and \(\bD\) is a realised \(\fL\)-sketch, then a sketch-morphism
  \(\cC \to \bD\) is the same as a model of \(\cC\) in \(\bD\).
\end{remark}

\begin{remark}
  Ordinarily, an \(\fL\)-theory is defined as a small \(\fL\)-complete \(\cV\)-category, with maps of
  theories being \(\fL\)-limit-preserving functors. Any such \(\cV\)-category produces a theory in our
  sense by taking all limiting cones to be marked, and any such \(\fL\)-limit preserving functor then
  becomes a morphism of sketches. Conversely, any theory in our sense is precisely a small \(\fL\)-complete
  \(\cV\)-category, since every diagram has a limit by definition, and any sketch morphism must preserve
  limits, as all limiting cones are marked. Thus the notions are equivalent, and for our purposes the
  definition of theories as special sketches will be easier to apply, especially when characterising them
  as injective objects with respect to an appropriate weak factorisation system (see \Cref{prop:theory is
  injective sketch}).
\end{remark}

\renewcommand\Im{\mathrm{Im}}
\newcommand\Sub{\mathrm{Sub}}
Finally, since we aim to apply Quillen's small object argument on the category of \(\cV\)-sketches, we must
ensure that the preconditions of the theorem are fulfilled. For the category itself, this means we require local
presentability, which will follow from the local presentability of \(\cV\) itself.
\begin{proposition}\label{prop:sketches is locally presentable}
  For \(\fL\) a set of weights, the category \(\fL\text{-}\Sk\) of small \(\fL\)-sketches is locally
  presentable.
\end{proposition}
However, we don't quite yet have the tools we will use to prove the proposition, as they will only be defined
in \Cref{sec:presheaves}. Thus we will prove the proposition at the end of the aforementioned section.

\section{Completing enriched sketches}\label{sec:completing sketches}
The core of our approach to completing enriched \(\fL\)-sketches is to find a weak factorisation system on
\(\Sk[\fL]\) whose injective objects are precisely \(\fL\)-theories. The candidate completion of an
\(\fL\)-sketch \((A,\cS)\) is then given by the factorisation of the unique map \((A,\cS) \to \bone\),
where \(\bone\) denotes the terminal sketch, which we show truly is the completion in \Cref{thm:completion
of sketches}. To construct the desired weak factorisation system, we use Quillen's small object argument
(\Cref{prop:small object argument}) on a set of maps injectivity to which corresponds to the three conditions
of theories given in \Cref{def:realised sketches}. To ease the construction of the maps of \(\fL\)-sketches,
we will make heavy use \Cref{prop:injective object surjective} to characterise the lifting properties in terms
of surjectivity of natural transformations between representable presheaves \(\Sk[\fL] \to \Set\) at certain
components. Thus we will begin by defining the covariant presheaves on \(\Sk[\fL]\) and transformations which
will serve as basic building blocks for the generators of the weak factorisation system on \(\Sk[\fL]\).


\subsection{Some useful presheaves and transformations on \texorpdfstring{\(\Sk[\fL]\)}{L-Sk} and
\texorpdfstring{\(\Cat[\cV]\)}{V-Cat}}\label{sec:presheaves}
This subsection is devoted to introducing the basic building blocks we need to construct the generating maps
for the weak factorisation system of \Cref{sec:sketch factorisation system}. Specifically, we construct
several simple covariant presheaves over \(\Sk[\fL]\), which importantly will turn out to be representable,
that allow to phrase the desired properties of the generating maps of \Cref{sec:sketch factorisation system}
in terms of surjectivity of natural transformations between pullbacks of these maps at certain components.

In fact, most of the presheaves we will construct will be given by restricting certain covariant presheaves
on \(\Cat[\cV]\), the category of small \(\cV\)-categories, along the forgetful functor \(U : \Sk[\fL] \to
\Cat[\cV]\) taking an \(\fL\)-sketch to its underlying \(\cV\)-category. To ease notation, we will generally
leave the precomposition with \(U\) implicit.

\begin{definition}
  We denote by \(\Ob : \Cat[\cV] \to \Set\) the functor taking a small \(\cV\)-category to its set of objects.
\end{definition}

\begin{definition}
  For any \(\cV\)-category \(S\), we denote by \(\Diag_S : \Cat[\cV] \to \Set\) the representable functor
  on \(S\). In other words, \(\Diag_S = \Cat[\cV](S,-)\).
\end{definition}

\begin{definition}
  For any object \(X \in \cV\), we denote by \(\Mor_X : \Cat[\cV] \to \Set\) the functor defined on
  \(\cV\)-categories by \(\Mor_X(A) = \biguplus_{a,b \in A} \cVo(X,A(a,b))\) and on sketch morphisms
  by composition with their hom-action.

  Note that for any morphism \(k : X \to Y \in \cV\), this extends to a natural transformation 
  \(k^* : \Mor_Y \to \Mor_X\) by precomposition in \(\cVo\), thereby giving a functor
  \[\Mor_{(-)} : \cV^\op \to \Set^{\Cat[\cV]}.\]

  We will simply write \(\Mor\) for the case when \(X = \bI\) is the monoidal unit.
\end{definition}

\begin{definition}
  We denote by \(\Iso\) the subfunctor of \(\Mor : \Cat[\cV] \to \Set\) taking a small \(\cV\)-category \(A\) to
  the set of isomorphisms in \(A\).
\end{definition}

\begin{definition}
  For any object \(X \in \cV\) and weight \(W : S \to \cV\), we denote by \(\Cones_{X,W}\) the functor
  \(\Cat[\cV] \to \Set\) defined on \(\cV\)-categories by \(\Cones_{X,W}(\cA) = \biguplus_{a \in A, D
  : S \to A} \cVo(X,\Cones_{W,D}(a))\),
  and on \(\cV\)-functors by extension of cones. When \(X\) is elided, it will always denote the monoidal
  unit of \(\cVo\), and we will implicitly identify \(\cVo(\bI,\Cones_{W,D}(a))\) with the \emph{set} of
  \(W\)-weighted cones over \(D\) with apex \(a\).
  
  For \(W \in \fL\), we denote by \(\MCones_{W} : \Sk[\fL] \to \Set\) the subfunctor of \(\Cones_{W}
  \circ U\) restricted to marked cones. Since morphisms of \(\fL\)-sketches preserve marked cones, this
  is a well-defined subfunctor.
\end{definition}

\begin{proposition}\label{prop:restriction transformation}
  The restriction operation defined in \Cref{def:restriction} extends to a transformation
  \[\Mor_X \times_\Ob \Cones_W \xto{\overline\res} \Cones_{X,W}\]
  by
  \[(f \in \cVo(X,A(a,b)), \gamma \in \Cones_{W,D}(b)) \mapsto \res_\gamma \circ f \in \Cones_{X,W}(A).\]
  Naturality follows from \Cref{prop:functor on restriction}.
\end{proposition}

\newcommand\diag{{\mathrm{diag}}}
\newcommand\apex{{\mathrm{apex}}}

\begin{proposition}
  The projections \(\Mor_X(A) \xto{\cod} \Ob(A)\), \(\Cones_{X,W}(A) \xto{\diag} \Diag_S(A)\), and
  \(\Cones_{X,W}(A) \xto{\apex} \Ob(A)\) are natural in \(A\).
\end{proposition}
\begin{proof}
  These all follow from the preservation of the relevant structure by \(\cV\)-functors. For example, a
  \(\cV\)-functor preserves the endpoints of morphisms; given \(f : X \to A(a,b)\) in \(\cV\), we have
  that \(\Mor_X(F)(f) = F_{a,b} \circ f: X \to B(F(a), F(b))\). Thus
  \[\cod(\Mor_X(F)(f)) = F(\cod(f)).\]
\end{proof}

\begin{proposition}\label{prop:sketch presheaves representable}
  The presheaves \(\Ob\), \(\Mor_X\), \(\Iso\), \(\Cones_{X,W}\) are representable.
  Furthermore, for any representable functor \(F : \Cat[\cV] \to \Set\), the functor \(F \circ U\) is
  representable. Finally, the subfunctor \(\MCones_W \subseteq \Cones_W\) is also representable.
\end{proposition}
\begin{proof}
  Letting \(\bI\) denote the \(\cV\)-category with one object and unit hom-object, it is immediate that
  \(\cV\)-functors \(\bI \to A\) are in bijection with objects of \(A\), witnessing representability of
  \(\Ob\). Similarly, the \(\cV\)-category \(\btwo_X\) with two objects \(0,1\) and hom-objects \(\btwo_X(0,0) =
  I = \btwo_X(1,1)\) and \(\btwo_X(0,1) = X\) and \(\btwo_X(1,0) = \emptyset\) represents \(\Mor_X\). This
  category is an enriched walking arrow \(\cV\)-category. \(\Iso\) is represented by an object \(\btwo^\cong\)
  constructed similarly to \(\btwo_X\), but taking \(\btwo^\cong(0,1) = I = \btwo(1,0)\) instead. 

  For representability of \(\Cones_{X,W}\), we split the problem in two steps. First we show that
  \(\Cones_{X,W}\) is naturally isomorphic to \(\Cones_{W'}\) for some \(W'\), and then we show
  \(\Cones_{W'}\) representable. For the first step, let \(W'\) be the copower \(W \otimes X\) in
  the functor \(\cV\)-category \([S,\cV]\). The universal property of the copower is that for any
  \(\cV\)-functor \(V : S \to \cV\), there is a isomorphism
  \[[X,[S,\cV](W,V)] \cong [S,\cV](W \otimes X, V),\]
  \(\cV\)-natural in \(V\). In particular this gives a bijection of sets
  \[\cVo(X,[S,\cV](W,V)) \cong [S,\cV](W \otimes X,V)_o,\]
  and unfolding the definition of \(\Cones_{X,W}\), these isomorphisms imply that
  \[\Cones_{X,W}(A) \cong \Cones_{W \otimes X}(A).\]
  Moreover, this construction is natural in \(A\) by the \(\cV\)-naturality of the above isomorphism.
  Next we show the representability of \(\Cones_W\). Effectively, we will construct a `generic' \(W\)-weighted
  cone over \(S\): Let \(\Col(W)\), called the \emph{collage}\footnote{
    The terminology collage was originally introduced in \cite{street1981} to mean a (op)lax bicolimit, in the
    context of bicategories of enriched categories and profunctors. Indeed, the explicit construction given here
    is the lax bicolimit of the weight \(W\) viewed as a \(\cV\)-profunctor \(I \proarrow S\), and a version of
    the explicit construction given here can be found in \cite[§6]{street1980}. The universal property for
    \(\cV\)-functors described here, rather than \(\cV\)-profunctors, is witness to the fact that the collage
    is further a cotabulator (in the sense of \cite{grandis1999}) for the horizontal arrow \(W : \bI \proarrow
    S\) in the pseudo-double category of small \(\cV\)-categories, \(\cV\)-functors, \(\cV\)-profunctors, and
    \(\cV\)-natural transformations.
  } of \(W\), be the following \(\cV\)-category:

  \begin{itemize}
    \item The objects are given by \(\Ob(\Col(W)) = \set{*} \uplus \Ob(S)\), adjoining to \(S\) another point.
    \item \(\Col(W)(i,j) = S(i,j)\) for \(i,j \in S\),
    \item \(\Col(W)(*,*) = \bI\) the monoidal unit,
    \item \(\Col(W)(*,i) = W(i)\) for \(i \in S\), and
    \item \(\Col(W)(i,*) = \emptyset\) for \(i \in S\).
  \end{itemize}
  Identities are given as in \(S\) or are trivial, and composition is given as in \(S\), is trivial, or is
  given by the hom-action of \(W\). There is an evident inclusion \(\iota_S : S \to \Col(W)\), given by
  mapping into the \(S\)-part of \(\Col(W)\), and effectively by construction there exists a \(W\)-weighted
  cone
  \[\eta : W \to \Col(W)(*,\iota_S)\]
  given by \(\eta_i = 1_{W_i}\). Unfolding definitions, one sees the data of a diagram \(D : S \to A\) and a
  \(W\)-weighted cone \(\gamma : W \to A(a,D)\) is precisely the same as an \(\cF\)-functor \(F : \Col(W)
  \to A\) such that \(D = F \circ \iota_S\) and \(\gamma = F_*\eta\), and this is natural in \(A\). This
  witnesses \(\Col(W)\) as a representing object for \(\Col_W\), as desired.

  Given a representable functor \(F \cong \Cat[\cV](A,-) : \Cat[\cV] \to \Set\), we have that
  \[F \circ U \cong \Cat[\cV](A, U-) \cong \Sk[\fL](\Disc(A), -),\]
  whereby we conclude that \(F \circ U\) is representable as well.

  Finally we show that \(\MCones_W\) is representable. Let \(\Col(W)\) denote the representing object
  of \(\Cones_W\). Representability of \(\Cones_W\) means that there exists a \(\eta \in \Cones_W(\Col(W))\)
  such that for every cone \(\gamma \in \Cones_W(A)\) there exists a unique \(\cV\)-functor \(\Col(W) \to A\)
  such that \(\gamma = F_*\eta\). Taking \(\MCol(W)\) to be the \(\fL\)-sketch \((\Col(W),\set{\eta})\), we
  have that every cone \(\gamma \in \Cones_W(\cA))\) induces a unique \(\cV\)-functor \(\Col(W) \to A\). Since
  morphisms of sketches are functors preserving marked cones, this \(\cV\)-functor is an \(\fL\)-sketch morphism
  \(\MCol(W) \to \cA\) if and only if the cone \(\gamma\) is marked. We conclude that \(\MCol(W)\) represents
  \(\MCones_W\).
\end{proof}
\begin{remark}
  As noted in the definition of \(\Mor_X\), any morphism \(f : Y \to X\) induces a natural transformation
  \(f^* : \Mor_X \to \Mor_Y\). By the fully faithfulness of the Yoneda embedding, this corresponds to a
  \(\cV\)-functor \(\btwo_f : \btwo_Y \to \btwo_X\), and this map can be chosen such that for any
  \(\cV\)-category \(A\), the restriction
  \[[\btwo_f, A] : [\btwo_X, A] \to [\btwo_Y, A]\]
  is the identity on objects. Note also that if \(\emptyset\) denotes the initial object, \(\btwo_\emptyset\)
  is the discrete \(\cV\)-category with two objects.
\end{remark}

As promised at the end of \Cref{sec:sketches and theories}, we are now in a position to prove that the category
of \(\fL\)-sketches is locally presentable.
\begin{proof}[Proof of \Cref{prop:sketches is locally presentable}]
  Recall that a \(\fL\)-sketch consists of a pair \((C, S)\) where \(S \subseteq \Cones_\fL(C)\) (where we
  define \(\Cones_\fL \coloneq \coprod_{W \in \fL} \Cones_W\)). In other words, the category of \(\cL\)-sketches
  is given by the following pullback of categories:
  \[\begin{codi}[tetragonal=base 6em height 4.5em]
      \obj {|(tl)| \Sk[\fL] & |(tr)| \Sub \\
        |(bl)| \Cat[\cV] & |(br)| \Set \\ };
      \mor tl \pi_S:-> tr \cod:-> br;
      \mor[swap] tl \pi_C:-> bl {{\Cones_{\fL}}}:-> br;
    \end{codi}\]
  where \(\Sub\) is the category of sets equipped with subsets and \(\cod\) is the projection given by
  \((U \subseteq X) \mapsto X\). Note that \(\Sub\) is locally finitely presentable, as it is equivalent
  to the category of monomorphisms in \(\Set\), which the category of models of a finite limit sketch, and
  \(\cod\) is accessible for similar reasons. Similarly, \(\Cat[\cV]\) is proven to be locally presentable
  under the assumption that \(\cV\) is locally presentable in \cite{kelly2001}, and \(\Cones_\fL\) is
  accessible by \cite[Example 2.17(2)]{adamek1994}, being a coproduct of representable functors.

  Furthermore, \(\cod\) is a fibration, and so in the terminology of \cite[§5.1]{makkai1989} it is a
  \emph{transportable functor}. In particular, by \cite[Prop. 5.1.1]{makkai1989}, the pullback of \(\cod\) along
  any functor is also a bipullback in the 2-category \(\Cat\), and so by \cite[Theorem 5.1.6]{makkai1989}
  and the fact that \(\cod\) and \(\Cones_\fL\) are accessible, their pullback \(\Sk[\fL]\) is also accessible.
  To show that \(\Sk[\fL]\) is locally presentable, it thus suffices to show that it is cocomplete.

  Let \((C_j, S_j) : J \to \Sk[\fL]\) be a diagram of \(\fL\)-sketches. Then we form the colimit \((C,S)\)
  by taking \(C = \colim_j C_j\) and \(S = \set{(\iota_j)_*\gamma \given \gamma \in S_j, j \in J}\),
  where \(\iota_j : C_j \to C\) is the coprojection at \(j \in J\). Then for any other sketch \((A,T)\)
  and sketch morphism \(f_j : (C_j,S_j) \to (A,T)\), i.e. \(\cV\)-functors \(f_j : C_j \to A\) with
  \((f_j)_*\gamma \in T\) for all \(\gamma \in S_j\), we have a unique \(\cV\)-functor \(f : C \to A\)
  such that \(f\iota_j = f_j\) given by \(C\) being a colimit in \(\Cat[\cV]\). Furthermore, we have
  for any \((\iota_j)_*\gamma \in S\) that \(f_*(\iota_j)_*\gamma = (f\iota_j)_*\gamma = (f_j)_*\gamma
  \in T\). We conclude that \((C,S)\) is the colimit of the diagram \((C_j, S_j)_{j \in J}\) in
  \(\Sk[\fL]\), as desired.
\end{proof}

\subsection{The weak factorisation system on \texorpdfstring{\(\Sk[\fL]\)}{L-Sk}}
\label{sec:sketch factorisation system}
Recall that an \(\fL\)-theory is a realised \(\fL\)-sketch such that every diagram has a marked cone, and
the class of marked cones is closed under restrictions along isomorphisms. In other words, it is an \(\fL\)-%
sketch such that for every weight \(W \in \fL\) the following criteria:
\begin{enumerate}
  \item Every \(S\)-shaped diagram in \(\cA\) has a marked \(W\)-weighted cone,
  \item Every marked \(W\)-weighted cone in \(\cA\) is a limiting cone,
  \item The class of cones \(\cS\) is closed under restriction along isomorphisms.
\end{enumerate}
Then, since each weight \(W \in \fL\) is treated separately, it thus suffices to find for each weight \(W\)
a set of maps \(I_W\), such that \(I_W\)-injectivity corresponds to the above criteria for the specific
weight \(W\). Taking \(I = \bigcup_{W \in \fL} I_W\), we find that the \(I\)-injectives are precisely
the \(\fL\)-theories. Since \(\fL\) and each \(I_W\) will be small, \(I\) will be small as well, thus satisfying
the preconditions for the small object argument (\Cref{prop:small object argument}).

Finally, to avoid reasoning explicitly about liftings against maps between pushouts and coproducts, we
characterise the above-mentioned properties as componentwise surjectivity of natural transformations between
(limits of) representables, which by the unenriched Yoneda lemma and \Cref{prop:injective object surjective}
then gives us the desired maps we use to define \(I_W\). For the remainder of this section we will fix an
\(\fL\)-sketch \(\cA = (A,\cS)\) and a weight \(W : S \to \cV \in \fL\).

To capture the existence of marked cones over any diagram, consider the projection \(\diag : \MCones_W \to
\Diag_S\) taking the marked \(W\)-weighted cones of an \(\fL\)-sketch to their underlying diagrams. To say
that the component \(\pi_\cA\) is surjective at some \(\cA\) is to say there exists for every \(S\)-shaped
diagram in \(\cA\) a marked cone. Furthermore, since the domain and codomain are representable
(\Cref{prop:sketch presheaves representable}), there exists by fully-faithfulness of the Yoneda embedding
a sketch-morphism
\[\ttcone_W : \ttCone_W^\dom \to \ttCone_W^\cod\]
such that \(\Sk[\fL](\ttcone_W, -) \cong \diag\) in the arrow category of \(\Set^{\Sk[\fL]}\). By
\Cref{prop:injective object surjective} injectivity of \(\cA\) to \(\ttcone_W\) is then equivalent
to there existence of marked cones over every diagram, as desired.


Next we want to find a collection of maps injectivity to which corresponds to all marked cones being limiting.
As with the previous case, we will characterise this in terms of surjectivity of maps between representable
presheaves. To ensure that we find a set of maps, rather than a proper class, we make crucial use of the
assumed strong generator \(\cG\) of \(\cVo\).
\begin{proposition}
  Fix a weight \(W : S \to \cV\), a \(\cV\)-category \(A\), and a strong generator \(\cG\) for \(\cV\).
  Then a \(W\)-weighted cone \(\lambda \in  \Cones_W(A)\) is limiting if and only if for any object \(G \in
  \cG\) and \(\gamma \in \Cones_{G,W}(A)\) over the same diagram, the preimage of \((\gamma,\lambda)
  \in \Cones_{G,W}(A) \times_{\Diag_S(A)} \Cones_{W}(A)\) under
  \[\Mor_G(A) \times_{\Ob(A)} \Cones_{W}(A) \xto{(\overline\res, \pi_2)} \Cones_{G,W}(A) \times_{\Diag_S(A)}
  \Cones_W(A)\]
  has exactly one element.
\end{proposition}
\begin{proof}
  Note that by definition, the preimage of \((\gamma,\lambda)\) under \((\overline\res,\pi_2)_A\) has exactly
  one element if and only if there exists a unique morphism \(f : \cV(G, A(a,l)\) such that
  \(\res_\lambda \circ f = \gamma\). But by \Cref{prop:generators detect limits}, this holding for every
  \(G \in \cG\) and cone \(\gamma\) is equivalent to \(\lambda\) being limiting.
\end{proof}

\begin{corollary}\label{cor:marked cones are limiting iff iso component}
  Fix a weight \(W : S \to \cV \in \fL\), an \(\fL\)-sketch \(\cA\), and a strong generator \(\cG\) for \(\cV\).
  Then all marked cones in \(\cA\) are limiting if and only if for every \(G \in \cG\), the component at
  \(\cA\) of the natural transformation
  \[\Mor_G \times_{\Ob} \MCones_{W} \xto{(\overline\res,\pi_2)} \Cones_{G,W} \times_{\Diag_S} \MCones_{W}\]
  is a bijection.
\end{corollary}
\begin{proof}
  \((\overline\res,\pi_2)_\cA\) is a bijection if and only if for every marked \(W\)-weighted cone
  \(\lambda\) in \(\cA\) and cone \(\gamma \in \Cones_{G,W}(\cA)\), the preimage of \((\gamma,\lambda)\)
  under the map \((\overline\res,\pi_2)_A\) has exactly one element. By the previous proposition, this is
  equivalent to \(\lambda\) being a limiting cone.
\end{proof}
Since the domains and codomains of the above transformations are between limits of representables
\(\Sk[\fL]\) is cocomplete and the Yoneda embedding preserves limits, these domains and codomains
themselves are representable (note that, as we're considering the Yoneda embedding \(\Sk[\fL]^\op \to
\Set^{\Sk[\fL]}\) into covariant presheaves, colimits in \(\Sk[\fL]\) turn into limits in the category
of covariant presheaves \(\Set^{\Sk[\fL]}\)). Thus, similar to the case for \(\ttcone_W\), we obtain by
the fully faithfulness of the Yoneda embedding a family of maps
\[\res_{G,W} : \ttRes_{G,W}^\dom \to \ttRes_{G,W}^\cod\]
such that \(\cA\) is \(\res_{G,W}\)-orthogonal if and only if the components of the above transformation
at \(\cA\) are bijective. In particular, the marked cones of \(\cA\) are limiting if and only if \(\cA\)
is orthogonal to \(\res_{G,W}\) for every \(G \in \cG\). Finally, to phrase this in terms of injectivity,
we use that by \Cref{prop:orthogonality from two injectivity} \(\cA\) is orthogonal to \(\res_{G,W}\) if
and only if it is injective to both \(\res_{G,W}\) and \(\nabla(\res_{G,W})\).

The last condition we must consider is the closure of the marked cones under restriction along isomorphisms.
To that end, consider the following pullback of presheaves:
\[\begin{codi}[tetragonal=base 10em height 4.5em]
  \obj {|(tl)| P & & |(tr)| \MCones_W \\
    |(bl)| \Iso \times_{\Ob} \MCones_{W} & |(bm)| \Mor \times_{\Ob} \Cones_{W} &
  |(br)| \Cones_W \\};
  \mor tl -> tr ->,hook br;
  \mor[swap] tl {{i}}:->,hook bl ->,hook bm {{\overline\res}}:-> br;
  \end{codi}\]
By construction, \(P(\cA)\) is the set of pairs of an isomorphism in \(\cA\) and a marked \(W\)-weighted cone
with apex the codomain of the isomorphism, with the property that restricting the cone along the isomorphism
yields another marked \(W\)-weighted cone. Then if the marked cones in \(\cA\) are closed under restriction
along isomorphisms, the inclusion \(i_\cA\) must be an isomorphism, and vice-versa. Since \(i_{\cA}\) is
already injective, it suffices to ask for surjectivity. In other words, we have the following proposition:
\begin{proposition}
  The marked cones of an \(\fL\)-sketch \(\cA\) are closed under restriction by isomorphisms if and only if
  \(i_\cA\) is a surjection.
\end{proposition}
Again the domain and codomain are representable, so \(i\) corresponds by the fully faithfulness of the
Yoneda embedding to a sketch-map
\[\ttiso_W : \ttIso_W^\dom \to \ttIso_W^\cod\]
injectivity to which corresponds to the closure of the set of marked cones under restriction along isomorphisms.

Putting all of these maps together, we define
\[I_W = \set{\ttcone_W, \ttiso_W} \cup \set{\ttres_{G,W}, \nabla(\ttres_{G,W}) \given G \in \cG}\]
and take \(I = \bigcup_{W \in \fL} I_W\), which gives us the following proposition:
\begin{proposition}\label{prop:theory is injective sketch}
  An \(\fL\)-sketch is \(I\)-injective if and only if it is an \(\fL\)-theory.
\end{proposition}
\begin{proof}
  An \(\fL\)-sketch is \(I\)-injective precisely when it is \(I_W\)-injective for each weight \(W \in \fL\), and
  \(I_W\)-injectivity corresponds by construction to the criteria for an \(\fL\)-sketch to be an \(\fL\)-theory.
\end{proof}

\subsection{Injective and orthogonal maps between theories}\label{sec:injective maps of theories}
Next we characterise when maps between \(I\)-injective objects are themselves \(I\)-injective and 
\(I\)-orthogonal, as that will be key in proving \Cref{thm:completion of sketches}. In particular,
we will show that a sketch-morphism between \(\fL\)-theories is right-orthogonal to \(I\) if and
only if it uniquely lifts \(\fL\)-weighted limiting cones.

\begin{definition}
  Let \(A,B\) be \(\cV\)-categories and \(W : S \to \cV\) a weight. A \(\cV\)-functor \(F : A \to B\)
  \emph{lifts} \(W\)-weighted limits for a diagram \(D : S \to A\) when
  \begin{itemize}
    \item for every limiting cone \(\lambda : W \To B(l,FD)\), there exists a cone \(\bar\lambda : W \To A(\bar
      l, D)\) with \(F(\bar l) = l\) and \(F\bar\lambda = \lambda\), and
    \item this cone \(\bar\lambda\) is limiting.
  \end{itemize}
  If furthermore there exists exactly one lift for every limiting cone, we will say that \(F\) \emph{uniquely
  lifts} \(W\)-weighted limits for \(D\).
\end{definition}
We will say that a \(\cV\)-functor \(F : A \to B\) (uniquely) lifts \(W\)-weighted limits when
\(F\) (uniquely) lifts \(W\)-weighted limits over \(D\) for \emph{every} diagram \(D : S \to A\).
If \(F\) (uniquely) lifts \(W\)-weighted limit for every weight \(W \in \fL\), we say it (uniquely)
lifts \(\fL\)-weighted limits.
%
%

\begin{proposition}\label{prop:char I-orthogonal}
  Suppose that \(F : \bA \to \bB\) is a morphism of \(\fL\)-theories. Then \(F\) is \(I\)-injective if and only
  if it lifts limits. Furthermore, \(F\) is \(I\)-orthogonal if and only if it uniquely lifts limits.
\end{proposition}
\begin{proof}
  We begin by characterising injectivity with respect to each of the maps we used to construct \(I\). Since
  lifting of limits is determined for each weight \(W : S \to \cV \in \fL\) individually, we fix such a weight.

  By \Cref{prop:injective object surjective} and the construction of \(\ttcone_W\), \(F\) is
  \(\ttcone_W\)-injective if and only if the naturality square 
  \[\begin{codi}[tetragonal=base 12em height 4.5em]
    \obj {\MCones_W(\bA) & \MCones_W(\bB) \\ \Diag_S(\bA) & \Diag_S(\bB) \\};
    \mor (MCones _WbA) {{\MCones_W(F)}}:-> (MCones _WbB) \diag_\bB:-> (Diag _SbB);
    \mor[swap] (MCones _WbA) \diag_\bA:-> (Diag _SbA) {{\Diag_S(F)}}:-> (Diag _SbB);
  \end{codi}\]
  is a weak pullback. This holds if and only if for every marked cone \(\gamma \in \MCones_W(\bB)\) over a
  diagram \(F D\) with \(D : S \to \bB\), there exists some marked cone \(\bar\gamma \in \MCones_W(\bA)\)
  over \(D\) with \(F_*\bar\gamma = \gamma\). Since \(\bB\) and \(\bA\) are \(\fL\)-theories, the marked
  cones are precisely the limiting cones. Thus \(F\) is \(\ttcone_W\)-injective if and only if \(F\) lifts
  \(W\)-weighted limiting cones. Furthermore, \(F\) is \(\ttcone_W\)-orthogonal when the above square is a
  proper pullback square, in which case the lift given earlier must be unique.

  A similar analysis shows that \(F\) is orthogonal to \(\ttres_{G,W}\) for each \(G \in \cG\) precisely if
  it for all cones \(\gamma \in \Cones_{G,W}(\bA)\) and \(\lambda \in \MCones_W(\bA)\) and maps \(f :
  G \to \bB(F(a), F(l))\) such that \(\res_{F_*\lambda} f = F_*\gamma\) there exists a unique map
  \(\bar f : G \to \bA(a,l)\) such that \(F(f) = f\). Since the marked cones of both \(\bA\) and \(\bB\)
  are limit cones by assumption, and maps of the form \(\bar f\) and \(f\) exist uniquely, we can conclude
  that this always holds. Finally we note that, by \Cref{prop:orthogonality from two injectivity}, \(F\)
  is injective to both \(\ttres_{G,W}\) and \(\nabla(\ttres_{G,W})\) if and only if it is orthogonal to
  \(\ttres_{G,W}\).

  Injectivity to \(\ttiso_W\) also holds always, as it corresponds to the property that for any isomorphism
  \(i : a \cong l\) in \(\bA\) and marked cone \(\lambda \in \MCones_W(\bA)\) with \(\res_{F_*\lambda}
  \circ F(i) \in \MCones_{W}(\bB)\), the cone \(\res_{\lambda} i\) is marked in \(\bA\). But since \(\bA\)
  is an \(\fL\)-theory, this again necessarily holds.

  In conclusion, we find that \(F\) is \(I\)-injective if and only if it is \(\ttcone_W\)-injective for
  every \(W \in \fL\), and \(I\)-orthogonal if and it is \(\ttcone_W\)-orthogonal. By the earlier analysis,
  this is equivalent to the lifting and unique lifting of limits, respectively.
\end{proof}

%
\subsection{The proof of the theorem}
We now have almost all the ingredients we need to prove the desired theorem, aside from a few small lemmas.
Specifically, in order to show that restriction along the generic model is fully faithful, we will need that
certain restriction maps \([i,\bB] : [Y,\bB] \to [X,\bB]\) uniquely lift limits for \(\fL\)-complete \(\bB\),
and so are right-orthogonal to \(I\). 

\begin{lemma}\label{lem:pointwise limit lifts}
  Let \(S\), \(X\), and \(A\) be \(\cV\)-categories and let \(D : S \to [X,A]\) be a \(\cV\)-functor
  and \(W : S \to \cV\) a weight. Given a family of limiting cones \((\lambda_x : W \To A(L_x, D(-)(x))\),
  there exists a unique way to extend \(L\) to a \(\cV\)-functor \(X \to A\) such that the family
  \((\lambda_x : W \To A(L(x), D(-)(x)))_{x \in X}\) is natural in \(x\). Furthermore, this transformation
  \(\lambda : W \To [X,A](L, D)\) is a limiting cone for \(D\).
\end{lemma}
\begin{proof}
  Let \(\tilde D : S \otimes P \to X\) denote the adjunct of \(D\), so that \(\tilde D(s,x) = D(s)(x)\).
  By Proposition 7.4 of \cite{borceux1975}, we find that \(x \mapsto L_x\) extends uniquely to a \(\cV\)-%
  functor \(L : X \to A\) such that the family \(\lambda_x : W \To A(L_x,\tilde D(-,x))\) is natural in
  \(x\). This data then constitutes a \(\cV\)-natural transformation \(\lambda : W \To [X,A](L,D)\);
  at each \(s \in S\) we have that \(\lambda_s : W(s) \To [X,A](L,Ds)\) is given by \((\lambda_x)_s\),
  where naturality in both \(x\) and \(s\) are ensured by naturality of \(\lambda_x\) in \(x\) and
  naturality of \((\lambda_x)_s\) in \(s\).

  To see that \(\lambda\) is a limiting cone, we must show that \(\res_{\lambda,F} : [X,A](F,L) \to \Cones_{W,D}(F)
  \) is invertible for each \(F \in [X,A]\). But for each \(x \in X\) we have that the following diagram
  commutes:
  \[\begin{codi}[tetragonal=base 12em height 4.5em]
      \obj {|(tl)| [X,A](F,L) & |(tr)| A(F(x), L_x) \\
      |(bl)| \Cones_{W,D}(F) & |(br)| \Cones_{W,\tilde D(-,x)}(F(x)) \\};
      \mor tl \pi_x:-> tr ["{{\res_{\lambda_x, F(x)}}}",swap]:-> br;
      \mor[swap] tl {{\res_{\lambda, F}}}:-> bl {{(\pi'_x)_*}}:-> br;
      \mor bl ->,dashed tr;
      \mor[swap] br {{\res_{\lambda_x,F(x)}^{-1}}}:[->,bend right=3em] tr;
    \end{codi}\]
  where \(\pi_x\) and \(\pi'_x\) are the projections/instantiations and \(\res_{\lambda_x, F(x)}\) is an isomorphism
  since \(\lambda_x\) is limiting. This gives a family of maps \(\res_{\lambda_x,F(x)}^{-1} (\pi'_x)_* :
  \Cones_{W,D}(F) \to A(F(x),L(x))\), and since both \((\pi_x)_*\) and \(\res_{\lambda_x,F(x)}^{-1}\) are natural
  in \(x\), this gives us a transformation \(\Cones_{W,D}(F) \to [X,A](F,L)\), which by construction is
  pointwise inverse to \(\res_{\lambda,F}\), and so is a proper inverse. Therefore \(\res_{\lambda,F}\) is
  an isomorphism for any \(F\), by which we conclude that \(\lambda\) is a limiting cone.
\end{proof}

\begin{lemma}\label{lem:objects restriction lifts limits}
  Let \(X\) and \(A\) be \(\cV\)-categories with \(X\) small. The restriction map \([i,X] : [X,A] \to
  [\Ob(X),A]\) taking functors to their actions on objects preserves and lifts uniquely all pointwise
  limits.
\end{lemma}
\begin{proof}
  Suppose we are given a weight \(W : S \to \cV\) and a diagram \(D : S \to [X,A]\).
  If \(\lambda : W \To [X,A](L,D)\) is a pointwise limit in \([X, A]\), then each of the projections
  \(\lambda_x : W \To A(L_x, D(-)(x))\) are limits, and so also constitutes a limit \(\lambda : W \To [\Ob(X),
    A](L,[i,X]D)\) in \([\Ob(X),A]\) as per \cite[§3.1]{kelly1982}.

  For creation of limits, suppose that \(\lambda : W \To [\Ob(X),A](L, [i,X] \circ D)\) is a pointwise limit
  in \([\Ob(X),A)]\). This means that each projection
  \[\lambda_x : W \To A(L(x), ([i,X]D)(-)(x)) = A(L(x), D(-)(x))\]
  is a limit, and so by \Cref{lem:pointwise limit lifts} \(\lambda\) extends uniquely to a limit
  \(\lambda : W \To [X,A](L, D)\), as desired.
\end{proof}

\begin{lemma}\label{lem:2 out of 3 for creation of limits}
  Let \(\cV\)-functors \(A \xto{F} B \xto{G} C\) be given such that \(GF\) and \(G\) preserve and lift uniquely
  \(W\)-weighted limits for \(D : S \to A\) and \(FD\) respectively. Then \(F\) also uniquely
  lifts \(W\)-weighted limits for \(D\).
\end{lemma}
\begin{proof}
  Let a limit cone \(\lambda : W \To B(l,FD)\) be given. Then \(G_*\lambda\) is a limiting cone since \(G\)
  preserves limits, so since \(GF\) uniquely lifts limits, there exists a unique limiting cone \(\bar
  \lambda : W \To A(\bar l,D)\) with \((GF)_*\bar\lambda = G_*\lambda\). Since \(F_*\bar\lambda\) and \(\lambda\)
  are both limiting cones, \(G\) uniquely lifts limits, and
  \[G_*F_*\bar\lambda = (GF)_*\bar\lambda = G_*\lambda,\]
  we conclude that \(F_*\bar\lambda = \lambda\).
\end{proof}

\begin{proposition}\label{prop:ioo lifts limits}
  Let \(A\) be a \(\cV\)-category. For any identity-on-objects \(\cV\)-functor \(F : X \to Y\), the
  restriction \(\cV\)-functor \([F,A] : [Y,A] \to [X,A]\) uniquely lifts pointwise limits.
\end{proposition}
\begin{proof}
  Since \(F\) is identity-on-objects, the following square of \(\cV\)-functors commutes
  \[\begin{codi}[tetragonal=base 7em height 4.5em]
      \obj {|(tl)| [Y,A] & |(tr)| [X,A] \\ |(bl)| [\Ob(Y),A] & |(br)| [\Ob(X),A] \\};
      \mor tl {{[F,A]}}:-> tr -> br;
      \mor[swap] tl -> bl equals br;
    \end{codi}\]
  Furthermore, by \Cref{lem:objects restriction lifts limits}, the two legs lift pointwise limits uniquely,
  and the bottom map is the identity, so by \Cref{lem:2 out of 3 for creation of limits}, the top map must
  also lift pointwise limits uniquely.
\end{proof}

We are now in a position to prove our main theorem.

\begin{theorem}\label{thm:completion of sketches}
  Let \(\cC\) be a small \(\fL\)-sketch. Then there exists a small \(\fL\)-theory \(\bC\) and a sketch
  morphism \(m : \cC \to \bC\) such that, for any (possibly large) \(\fL\)-complete \(\cV\)-category \(\bD\),
  restriction of models along \(m\) induces an equivalence of \(\cV\)-categories
  \[m^* : \Mod(\bC,\bD) \simeq \Mod(\cC ,\bD)\]
\end{theorem}
\begin{proof}
  Let \(\cC\) be an \(\fL\)-sketch. Then the unique map \(\cC \to \bone\) to the terminal sketch
  factors as \(\cC \xto{m} \bC \to \bone\), where \(\bC\) is an injective object; as injective objects
  are theories, this will be our candidate ``free completion'' of \(\cC\) to a theory. Now let \(\bD\) be
  given as in the statement of the theorem. We are to show that restriction of models in \(\bD\) along \(m\)
  is an equivalence of \(\cV\)-categories, for which it suffices to show that the restriction is enriched
  fully faithful and essentially surjective on objects.

  For essential surjectivity, let a model \(F \in \Mod(\cC, \bD)\) be given. Since \(\bD\) is potentially large,
  we need to cut down the size to be able to use our factorisation system. In view of this, let \(\bD'\) denote
  the closure of the full image of \(F\), the full subcategory of \(\bD\) with objects those in the image of
  \(F\), under \(\fL\)-limits, which is small by \cite[§3.5]{kelly1982} since the 
  full image of \(F\) is small. Further let \(F'\) be the factorisation of \(F\) through this image. Then
  \(\bD'\), being small, may be viewed as an \(\fL\) theory, so the diagram below commutes in \(\Sk[\fL]\):
  \[\begin{codi}
    \obj {|(tl)| \cC & |(tr)| \bD' & |(trr)| \bD \\ |(bl)| \bC & |(br)| \bone & |(brr)| \bone \\};
      \mor tl F':-> tr -> br;
      \mor[swap] tl m:-> bl -> br;
      \mor tr hookrightarrow trr -> brr;
      \mor br equals brr;
      \mor bl h:dashed,-> tr;
    \end{codi}\]
  Since \(\bD'\) is a theory, the map \(\bD' \to \bone\) is in the right class of the weak factorisation
  system (as per \Cref{prop:theory is injective sketch}), and by construction the map \(m\) is in the left
  class of the weak factorisation system on \(\Sk[\fL]\). Thus there exists a lift \(h : \bC \to \bD'\) with
  \(hm = F'\). Now postcomposing \(F'\) with the inclusion \(\bD' \hookrightarrow \bD\) gives the desired
  factorisation of \(F\). Thus restriction along \(m\) is strictly surjective.

  For enriched fully faithfulness, we must show that restriction along \(m\) induces an isomorphism:
  \[\Mod(\bC,\bD)(F,G) = \Nat(F,G) \cong \Mod(C, \bD)(Fm, Gm) = \Nat(Fm,Gm).\]
  Again, because \(\bD\) may be large, we must cut down the size to be able to reason
  about \(\Sk[\fL]\)-morphisms. Let \(\bD'\) denote the closure under \(\fL\)-limits of the union of the full
  image of \(F\) and the full image of \(G\). Since \(\bC\) is small, the full images of both \(F\) and \(G\)
  are small, whereby their union is as well. Thus we have that \(\bD'\) is small as well, and thus an
  \(\fL\)-theory. Now let \(F'\) (resp. \(G'\)) denote the factorisation of \(F\) (resp. \(G\)) through
  \(\bD'\). Then, since \(\bD'\) is a full \(\cV\)-subcategory of \(\bD\), we have that \(\Nat(F',G') =
  \Nat(F,G)\) and \(\Nat(F'm,G'm) = \Nat(Fm,Gm)\). To show that the restriction along \(m\) induces an
  isomorphism
  \[\Mod(\bC,\bD)(F,G) \cong \Mod(\cC,\bD)(Fm,Gm)\]
  it suffices to show that it induces an isomorphism
  \[\Nat(F',G') \cong \Nat(F'm,G'm).\]
  By the Yoneda lemma for ordinary categories, it suffices to show for each object \(X \in \cVo\) that
  \[\cVo(X, (-\circ m)_{F',G'}) : \cVo(X,\Nat(F',G')) \cong \cVo(X,\Nat(F'm, G'm))\]
  is a bijection of sets.  But for any \(\phi \in \cVo(X,\Nat(F'm,G'm))\), the following square commutes in
  \(\Sk[\fL]\):
  \[\begin{codi}[tetragonal=base 6em height 4.5em]
      \obj {|(tl)| \cC & |(tr)| [\btwo_X,\bD'] \\ |(bl)| \bC & |(br)| [\btwo_\emptyset,\bD'] \\};
      \mor tl {{\seq{\phi}}}:-> tr {{[\btwo_!,\bD']}}:-> br;
      \mor[swap] tl m:-> bl {{\seq{F',G'}}}:-> br;
      \mor bl {{\exists!\bar\phi}}:->,dashed tr;
    \end{codi}\]
  Furthermore, \([\btwo_!, \bD']\) is an identity-on-objects \(\cV\)-functor between \(\fL\)-theories, so by
  \Cref{prop:ioo lifts limits} and \Cref{prop:char I-orthogonal}, it is also orthogonal to \(I\) in
  \(\Sk[\fL]\). Thus there exists a unique lift \(\bar\phi : \bC \to [\btwo_X,\bD']\), which corresponds to
  a \(\cV\)-functor \(\btwo_X \to[\bC, \bD']\), and so further a \(\cV\)-natural transformation
  \(\bar\phi : X \to \Nat(F', G')\) by \Cref{prop:sketch presheaves representable}. Existence shows
  surjectivity and uniqueness shows injectivity,
  of \(\cVo(X,(- \circ m)_{F',G'})\), whereby we conclude that it is a bijection. Thus restriction along \(m\)
  is enriched fully faithful.
\end{proof}

Furthermore, since restriction along \(m\) induces an equivalence, we in fact have that the \(\fL\)-theories
\emph{almost} form a reflective subcategory of the category of \(\fL\)-sketches; we have a reflection
(the completion), but it is unique only up to equivalence, not isomorphism. In other words, we have the
following corollary.
\begin{corollary}\label{cor:weak reflection of theories in sketches}
  The inclusion \(\iota : \Th[\fL] \hookrightarrow \Sk[\fL]\) has a left biadjoint when viewing both as 2-categories
  with 2-cells \(\cV\)-natural transformations.
\end{corollary}
\begin{proof}
  By Theorem 9.17 of \cite{fiore2006}, it suffices to show for each \(\fL\)-sketch \(\cC\), the
  arrow \(m : \cC \to \bC\) as given by \Cref{thm:completion of sketches} is biuniversal, in the sense
  that the restriction \(m^*_\bD : \Th[\fL](\bC,\bD) \to \Sk[\fL](\cC,\bD)\) is an equivalence
  for any \(\fL\)-theory \(\bD\). We show in \Cref{thm:completion of sketches} that the restriction
  is an equivalence of \(\cV\)-categories \(\Mod(\bC,\bD) \simeq \Mod(\cC,\bD)\), and the categories
  \(\Th[\fL](\bC,\bD)\) and \(\Sk[\fL](\cC,\bD)\) are simply the respective underlying categories.
  In particular, the \(\cV\)-equivalence from \Cref{thm:completion of sketches} restricts to an
  equivalence of categories \(\Th[\fL](\bC,\bD) \simeq \Sk[\fL](\cC,\bD)\), as desired.
\end{proof}

Another useful result that follows from \Cref{thm:completion of sketches} is that any small \(\cV\)-category
has a free completion under \(\fL\)-weighted limits.
\begin{corollary}\label{cor:free completion}
  For any small \(\cV\)-category \(A\), there exists an \(\fL\)-complete \(\cV\)-category \(\bar A\) and
  \(\cV\)-functor \(m : A \to \bar A\), such that for any other \(\fL\)-complete \(\cV\)-category \(\bB\),
  the restriction
  \[m^* : \fL\mhyphen\mathrm{Cont}[\bar A, \bB] \to [A,\bB]\]
  is an equivalence of \(\cV\)-categories.
\end{corollary}
\begin{proof}
  Let \(\cA = (A,\emptyset)\) be the \(\fL\)-sketch with \(A\) as underlying \(\cV\)-category and with no
  marked cones. Then its completion \(\bA\) as per \Cref{thm:completion of sketches} has the desired properties.
\end{proof}

\begin{remark}
  Classically the free completion of a small \(\cV-\)category \(A\) under a class \(\fL\) of weights
  for limits is given as a certain full subcategory of the opposite of the presheaf \(\cV-\)category
  \([A,\cV]^\op\), using the fact that the presheaf category \([A,\cV]\) is the free small cocompletion
  of \(A^\op\). On the other hand, the free completion of \Cref{cor:free completion} is built essentially
  by iteratively adding new cones and forcing them to become limiting, without any inherent reference to
  presheaves. Therefore the completion provided by \Cref{cor:free completion} is somewhat different from,
  although of course equivalent to, the   classical construction of free completions of \(\cV\)-categories
  under some set of weighted limits.
\end{remark}

\section{Applications of our approach}\label{sec:extensions}
This section is devoted to showing the flexibility of our approach. We show how the proof method easily adapts
to produce other theorems by changing some small features of the set-up, most---if not all---of which are
non-obvious to derive by Kelly's \cite{kelly1982} approach to the completion of enriched limit sketches.
In total, we cover three generalisations of the proof.

The first generalisation is to merely force only the marked cones to become limiting, without necessarily
adding limiting cones for all other diagrams. This is called the realisation of a sketch, and has some
stronger properties than the completion we constructed in \Cref{sec:completing sketches}. We show how
the proof method of \Cref{sec:completing sketches} can be adapted to construct the realisation with the
desired properties by merely dropping the maps \(\ttCone_W\) from the generating set of the weak
factorisation system.

In another direction, one extend the sketches with a set of weighted cocones, to be interpreted as colimiting
cocones in models. We will call these limit-colimit sketches, or mixed sketches, and they are useful
in representing non-algebraic structures. In \cite{makkai1989}, ordinary unenriched mixed sketches are
shown to be equivalent in expressive power to theories over the infinitary logic \(L_{\infty,\infty}\),
and their categories of models are the accessible categories. We show how our proof method can be used
to provide a similar completion result as \Cref{thm:completion of sketches} for enriched mixed sketches.

 Finally, we consider a situation where the morphisms between models are taken to be different than mere
 enriched natural transformations. Our case study is that of enhanced 2-limit sketches \cite{arkor2024},
 a recent approach to 2-dimensional sketches providing fine control over the strictness of maps so as
 to support modelling more complex categorical structures such as monoidal fibrations. We show that,
 under some relatively mild constraints on the weights, the completion provided by \Cref{thm:completion
 of sketches}, which is stated in terms of strict (enhanced) 2-natural transformations, also acts
 as a completion with respect the weaker homomorphisms of models presented in \cite{arkor2024}.
 Here the proof method really shines, as core of the proof of \Cref{thm:completion of sketches}
 can be carried through with small modifications, under the assumption that certain maps
 lift the weighted limits under consideration, a property most weights of interest satisfy.

\subsection{Realisation of sketches}
Rather than extending an \(\fL\)-sketch to an \(\fL\)-complete \(\cV\)-category, we can choose to make only
the marked cones limiting, without adding new limit cones for other diagrams. As per \Cref{def:realised
sketches}, such sketches called realised. By \Cref{cor:marked cones are limiting iff iso component}, an
\(\fL\)-sketch is realised if and only if it is injective to the set
\[J = \set{\ttres_{G,W}, \nabla(\ttres_{G,W}) \given G \in \cG W \in \fL},\]
using that orthogonality can be stated in terms of injectivity by \Cref{prop:orthogonality from two injectivity}.

Taking the weak factorisation system on \(\Sk[\fL]\) generated by \(J\) the factorisation
\(\cC \xto{m} \bC \to \bone\), we in fact obtain an ordinary factorisation system, wherefore
the factorisation \(\cC \to \bC \to \bone\) for an \(\fL\)-sketch \(\cC\) is unique up to
isomorphism of \(\fL\)-sketches, not mere equivalence. Furthermore, for any realised
sketch \(\bD\), we have by the same kind of argument as earlier that restriction \(m^* :
\Sk[\fL](\bC,\bD) \to \Sk[\fL](\cC,\bD)\) is fully faithful and surjective on objects. In
fact, the restriction must be \emph{bijective} on objects, since the solution \(\bar F\) as in
\[\begin{codi}
  \obj {\cC & \bD \\ \bC & \bone \\};
  \mor cC F:-> bD -> bone;
  \mor[swap] cC m:-> bC -> bone;
  \mor bC \bar F:->,dashed bD;
\end{codi}\]
is unique. Because restriction is fully faithful and bijective on objects, it is an isomorphism of
\(\cV\)-categories, meaning that the following proposition holds:
\begin{theorem}\label{thm:realisation}
  Let \(\cC\) be any \(\fL\)-sketch. Then there exists, unique up to isomorphism, a realised \(\fL\)-sketch
  \(\bC\) and a sketch-morphism \(m : \cC \to \bC\), such that for any other realised sketch \(\bD\), the
  restriction
  \[m^* : \Mod(\bC,\bD) \to \Mod(\cC,\bD)\]
  is an isomorphism of \(\cV\)-categories.
\end{theorem}

\begin{corollary}
  Viewing \(\RealSk[\fL]\) and \(\Sk[\fL]\) as 2-categories with 2-cells the \(\cV\)-natural transformations,
  the inclusion \(i : \RealSk[\fL] \hookrightarrow \Sk[\fL]\) has a left 2-adjoint \(L\) given by the realisation of
  a sketch.
\end{corollary}

\subsection{Limit-Colimit sketches}
Until now, we have only considered limit sketches. An obvious generalisation is to mark a class of weighted
cocones as well as cones, having models be \(\cV\)-functors taking cones to limiting cones and cocones to 
colimiting cocones. They allow for capturing non-algebraic structures, and are classically in fact equivalent
in expressive power to the infinitary first-order logic \(L_{\infty,\infty}\) \cite{makkai1989}. They are also
closely related to the notion of accessibility, which was also introduced in \emph{op. cit.}

Kelly's approach to completing limit sketches, using comodels and enriched Kan extensions, makes fundamental
use of the fact that representable functors preserve limits. Since representable functors famously do not
preserve most colimits, Kelly's argument does not obviously adapt to mixed sketches. Meanwhile, our approach
very easily adapts to mixed sketches, as we shall see below, by making small alterations to the generating
set for the weak factorisation system.

For the remainder of this section, fix two sets of weights \(\fL\) and \(\fC\). We begin by extending the notion
of \(\fL\)-limit sketches (resp.\ theories) to \(\fL\)-limit, \(\fC\)-colimit sketches (resp.\ theories).
\begin{definition}
  An \((\fL,\fC)\)-sketch is a triple \((A,L_A,C_A)\) with \(A\) a \(\cV\)-category, \(L_A\) a class of
  \(\fL\)-weighted cones, and \(C_A\) a class of \(\fC\)-weighted cocones. A morphism of sketches
  \(F : (A,L_A, C_A) \to (B, L_B, C_B)\) is a \(\cV\)-functor \(F : A \to B\) such that \(F_*\gamma \in L_B\)
  for every cone \(\gamma \in L_A\) and \(F_*\gamma \in C_B\) for every cocone \(\gamma \in C_A\).
\end{definition}

We extend the definitions of models, homomorphisms of models, realised sketches, and theories in a similar
manner.
%

To find a set of \((\fL,\fC)\)-sketch morphisms injectivity to which corresponds being theories, we will
extend the set of maps \(I_\fL\) we constructed in \Cref{sec:sketch factorisation system}. Let \(i_\fL
: \Sk[\fL] \to \Sk[(\fL,\fC)]\) denote the obvious inclusion, and let \(u_\fL : \Sk[(\fL,\fC)] \to \Sk[\fL]\)
denote the obvious forgetful functor. Further let \((-)^\op : \Sk[(\fL,\fC)] \cong \Sk[(\fC,\fL)]\)
denote the isomorphism of categories taking the underlying \(\cV\)-category to its opposite and swapping the
set of cones and cocones. Unfolding the definition of \((\fL,\fC)\)-theories and noting that the cones and
cocones are completely separate, it is clear that an \((\fL,\fC)\)-sketch \(\cA\) is an \((\fL,\fC)\)-theory
if and only if \(u_\fL(\cA)\) and \(u_\fC(\cA^\op)\) are theories. But \(u_\fL(\cA)\) is a theory
precisely when is is injective to \(I_\fL\), and this holds precisely when \(\cA\) is injective to
\[J_\fL = \set{i_\fL(f) \given f \in I_\fL}.\]
Similarly, \(u_\fC(\cA^\op)\) is a theory if and only if \(\cA\) is injective to
\[J_\fC = \set{i_\fC(f)^\op \given f \in I_\fC}.\]
We thus conclude that \(\cA\) is an \((\fL,\fC)\)-theory if and only if \(\cA\) is injective to
\(J_\fL \cup J_\fC\).

Finally, note that the propositions of \Cref{sec:injective maps of theories} dualise, and thus hold for
(pointwise) weighted colimits as well. This means that the proof of \Cref{thm:completion of sketches} can
be carried out in this more general settings as well, giving us the following result:
\begin{theorem}\label{thm:colimit completion}
  Let \(\cC\) be a small \((\fL,\fC)\)-sketch. Then there exists a small \((\fL,\fC)\)-theory \(\bC\) and a
  sketch morphism \(m : \cC \to \bC\) such that, for any (possibly large) \(\fL\)-complete, \(\fC\)-cocomplete
  \(\cV\)-category \(\bD\), restriction of models along \(m\) induces an equivalence of \(\cV\)-categories
  \[m^* : \Mod(\bC,\bD) \simeq \Mod(\cC ,\bD)\]
\end{theorem}

\begin{corollary}
  The inclusion \(\iota : \Th[(\fL,\fC)] \hookrightarrow \Sk[(\fL,\fC)]\) has a left biadjoint when viewing both as
  2-categories with 2-cells \(\cV\)-natural transformations.
\end{corollary}
\begin{proof}
  The proof is exactly the same as \Cref{cor:weak reflection of theories in sketches}.
\end{proof}

Finally, much like completions of a \(\fL\)-sketches provide completions of \(\cV\)-categories under
\(\fL\)-limits, completions of \((\fL,\fC)\)-sketches provide a \emph{bicompletion} of \(\cV\)-categories
under \(\fL\)-limits and \(\fC\)-colimits.
\begin{corollary}
  For any small \(\cV\)-category A, there exists an \(\fL\)-complete and \(\fC\)-cocomplete \(\cV\)-category
  \(\bar A\) and a functor \(m : A \to \bar A\), such that for any other \(\fL\)-complete and \(\fC\)-cocomplete
  \(\cV\)-category \(\bB\), the restriction
  \[m^* : (\fL,\fC)\mhyphen\mathrm{Bicont}[\bar A, \bB] \to [A, \bB]\]
  is an equivalence of \(\cV\)-categories.
\end{corollary}

\subsection{Completing enhanced 2-limit sketches}
Finally, we will show how our approach to completing sketches to resolves an open problem of \cite{arkor2024}
regarding \emph{enhanced 2-sketches}. Enhanced 2-sketches were introduced in \cite{arkor2024} with the
intent to accurately capture the semi-strict nature of 2-categorical structures as found in literature.
For example, a monoidal fibration is defined as a strict monoidal functor that is also a Grothendieck
fibration, satisfying some compatibility conditions. An enhanced 2-sketch is simply a limit sketch enriched
over the category of full embeddings (see \Cref{def:full embedding}), and a model of such a sketch is a
limit preserving functor. However, a homomorphism of such models is taken to be a weak (e.g. pseudo or lax)
natural transformation in which certain naturality squares are identities, as determined by the domain. We
show that for any enhanced limit 2-sketch \(\cC\), its enhanced 2-category of models and \emph{weak}
homomorphisms---e.g. the enhanced 2-category of monoidal categories and strong or lax monoidal functors---
is equivalent to the analogous enhanced 2-category of models of its completion as obtained by
\Cref{thm:completion of sketches}, assuming some mild conditions on the weights involved. This answers
one of the open questions of \cite{arkor2024} regarding relation between enhanced 2-sketches and enhanced
2-theories.

We begin by recalling the basic notions of enhanced 2-category theory: enhanced 2-categories, their functors,
and various sorts of enhanced 2-natural transformations. We then define the enhanced 2-categories of models
for an enhanced 2-sketch. After that we give the specific condition on weights (\Cref{def:w-lifting}) we
require for the enhanced completion theorem, as well as some properties thereof. Finally we prove the
completion theorem (\Cref{thm:enhanced completion}). We the section end with examples of weights satisfying
the condition (\Cref{def:w-lifting}) as well some categorical structures which can be modelled using such
weights.

\begin{definition}[{\cite{lack2012a}}]\label{def:full embedding}
  A \emph{full embedding} is an ordinary functor \(F : C \to D\) which is fully faithful and injective
  on objects. We denote the full subcategory of \(\Cat^\to\) spanned by full embeddings by \(\cF\).
\end{definition}
\begin{notation}\label{rem:full embedding}
  The domain of the full embedding will be called the category tight objects, and the codomain the category
  of loose objects.
\end{notation}

\begin{definition}
  An enhanced 2-category is a category enriched in \(\cF\), an enhanced 2-functor is an \(\cF\)-enriched
  functor, and a \emph{tight} enhanced 2-natural transformation is an \(\cF\)-enriched natural transformation.
\end{definition}

In essence, and \(\cF\)-category \(\bA\) consists of a pair of 2-categories \(\bA_\tau\) and \(\bA_\lambda\)
and a locally fully faithful, identity-on-objects, and injective-on-1-cells 2-functor \(J_\bA : \bA_\tau \to
\bA_\lambda\). The 1-cells of \(\bA_\tau\), and their image under the embedding, are called tight, and
the 1-cells in \(\bA_\lambda\) are called loose.

\begin{example}
  A very natural example of an \(\cF\)-category is the \(\cF\)-category of monoidal categories with tight
  morphisms being strict monoidal functors and loose morphisms strong monoidal functors, and 2-cells being
  monoidal natural transformations.
\end{example}

\begin{example}[{\cite[Example 3.2]{lack2012a}}]
  Any 2-category \(A\) can be turned into an \(\cF\)-category \(A^+\) in which all 1-cells are tight, and
  any \(\cF\)-category arising in this way is called \emph{chordate}. An example of particular interest
  in this paper is \(\Cat^+\), which will serve as the \(\cF\)-category in which we interpret sketches for
  2-categorical structures.
\end{example}

Beyond the enriched natural transformations between \(\cF\)-functors, we also want to consider weaker notions,
such as pseudonatural or lax transformations. Furthermore, we can use the additional data of tightness to find
a semi-weak notion as follows:
\begin{definition}[{\cite{arkor2024}}]
  Let \(w \in \set{s, p, l, c}\) be a notion of strictness. A loose \(w\)-natural transformation \(\phi\)
  between \(\cF\)-functors \(F,G : \bA \to \bB\) is a \(w\)-natural transformation of 2-functors
  \(\phi : \bA_\lambda \to \bB_\lambda\) such that the naturality squares
  \[\begin{codi}
  \obj {Fa & Fb \\ Ga & Gb \\};
  \mor Fa Ff:-> Fb \phi_b:-> Gb;
  \mor[swap] Fa \phi_a:-> Ga Gf:-> Gb;
  \obj at ($(Fa)!0.5!(Gb)$) {\phi_f};
  \end{codi}\]
  are identities for tight morphisms \(f \in \bA_\tau(a,b)\).
\end{definition}
This notion of transformation is what allows to \emph{sketch} e.g. monoidal categories and strong monoidal
functors, where the tensor product is to be preserved only up to isomorphism but the structural maps between
the various products of the category, as required when defining the sketch, are preserved strictly.

\begin{remark}
  In \cite{arkor2024} they consider a slightly more general notion of loose \(w\)-natural transformations,
  where \(w' \le w\) is another notion of strictness. There the naturality squares are taken to be \(w'\)-cells,
  rather than only identity cells. As all examples we have in mind are in the case where \(w' = s\), and this
  assumption simplifies the theory, we will keep to the slightly less general notion.
\end{remark}

\newcommand\bFun{{\mathbb{F}\mathrm{un}}}
\newcommand\bMod{{\mathbb{M}\mathrm{od}}}
\newcommand\Lan{{\mathrm{Lan}}}
\newcommand\Ran{{\mathrm{Ran}}}

For \(\cF\)-categories \(\bA, \bB\), we have an \(\cF\)-category \(\bFun_w(\bA,\bB)\) whose 
\begin{itemize}
  \item objects are \(\cF\)-functors \(\bA \to \bB\),
  \item tight 1-cells are strict tight \(\cF\)-natural transformations,
  \item loose 1-cells are loose \(w\)-natural transformations, and
  \item 2-cells are modifications.
\end{itemize}
For an \(\cF\)-sketch \(\cC\) and an \(\fL\)-complete \(\cF\)-category \(\bD\), we denote by \(\bMod_{w}(\cC,
\bD)\) the full sub-\(\cF\)-category of \(\bFun_{w}(C,D)\) consisting of models. Note that in \(\bMod_w(\cC,
\bD)\), the loose homomorphisms of models are loose \(w\)-natural transformations, thus capturing the weakened
notion of homomorphisms we wanted.

As mentioned at the start of the section, we will require some restriction on the weights we allow to take
limits of in our sketches. In the proof of \Cref{thm:completion of sketches}, we make particular use of
the fact that the restrictions \([\bA,\bB] \to [\Ob(\bA),\bB]\) uniquely lift limits (see \Cref{lem:objects
restriction lifts limits}). This is not generally the case for the restrictions \(\bFun_w(\bA,\bB) \to
[\Ob(\bA),\bB]\), but does in fact holds for certain useful weights. This motivates the following definition.
\begin{definition}\label{def:w-lifting}
  We will say that a weight \(W : \bS \to \bF\) is \emph{\(w\)-lifting} if for any small \(\cF\)-category
  \(\bA\) and \(W\)-complete \(\cF\)-category \(\bB\), the restriction map \(U : \bFun_{w}(\bA,\bB) \to
  [\Ob(\bA),\bB]\) \emph{uniquely} lifts pointwise \(W\)-weighted limits.
\end{definition}

For a \(w\)-lifting weight \(W\), if \(W\)-weighted limits exist in the codomain \(\bB\), then they exist
in the functor categories \(\bFun_w(\bA,\bB)\) and are preserved by the restrictions \(U : \bFun_w(\bA,\bB)
\to [\Ob(\bA),\bB]\).

\begin{lemma}\label{lem:enhanced forget preserves limits}
  Let \(W : S \to \cF\) be a \(w\)-lifting weight and \(\bB\) a \(W\)-complete \(\cF\)-category. Then for
  any small \(\cF\)-category \(\bA\), the category \(\bFun_w(\bA,\bB)\) is \(W\)-complete and the restriction
  \(U : \bFun_w(\bA, \bB) \to [\Ob(\bA),\bB]\) preserves \(W\)-limits.
\end{lemma}
\begin{proof}
  Let \(D : S \to \bFun_w(\bA,\bB)\) be a diagram. For the first part we can compute the \(W\)-weighted limit
  of \(UD : S \to [\Ob(\bA),\bB]\), since limits in the latter are computed pointwise. Since \(W\) is
  \(w\)-lifting, this limit lifts uniquely to a limit of \(D\) in \(\bFun_w(\bA,\bB)\). Furthermore, the image
  of this limit under the restriction \(U\) is is a limit by construction. Thus, for any other limit of
  \(D\), we have an isomorphism with the lift of the limit of \(UD\), which is then preserved by the
  restriction \(U\). Therefore limits are preserved by \(U\) as well.
\end{proof}

Furthermore, we have that for a \(W\)-lifting weight, restrictions along general identity-on-objects functors
preserve \(W\)-limits.

\begin{lemma}
  Suppose that \(W : S \to \cF\) is a \(w\)-lifting weight. Let \(F : \bX \to \bY\) be an identity-on-objects
  \(\cF\)-functor between small \(\cF\)-categories and \(\bB\) a \(W\)-complete \(\cF\)-category. The
  restriction \(r \coloneq \bFun_w(F,\bB) : \bFun_w(\bY,\bB) \to \bFun_w(\bX,\bB)\) preserves \(W\)-weighted
  limits.
\end{lemma}
\begin{proof}
  Note that we have the following commutative square of \(\cF\)-functors:
  \[\begin{codi}[tetragonal=base 8em height 4.5em]
    \obj {|(tl)| \bFun_w(\bY,\bB) & |(tr)| \bFun_w(\bX,\bB) \\
      |(bl)| [\Ob(\bY),\bB] & |(br)| [\Ob(\bX),\bB] \\};
    \mor tl r:-> tr U_\bX:-> br;
    \mor[swap] tl U_\bY:-> bl equals br;
  \end{codi}\]
  where the vertical maps are as in the definition of \(W\) being \(w\)-lifting. Furthermore, since \(\bB\)
  is \(W\)-complete, the \(\cF\)-category \([\Ob(\bX),\bB]\) is complete and \(U_\bY, U_\bX\) preserve
  \(W\)-limits. In particular, given a diagram \(D : S \to \bFun_w(\bY,\bB)\), we have that \(U_\bY D
  = U_\bX F D\) has a limit, which then lifts uniquely to both \(\bFun_w(\bX,\bB)\) and \(\bFun_w(\bY,\bB)\).
  Finally, \(r\) must preserve this limit \(\lambda\), since \(r\) preserves \emph{cones}, and there exists
  a unique cone over \(U_\bX r(\lambda) = U_\bY(\lambda)\), which is further limiting.
\end{proof}

With these properties of \(w\)-lifting weights established, we have precisely the tools to mimic the proof of
\Cref{thm:completion of sketches} in the enhanced 2-categorical setting:
\begin{theorem}\label{thm:enhanced completion}
  Let \(\cC\) be an \(\fL\)-sketch and suppose that all weights in \(\fL\) are \(w\)-lifting. Then there exists
  an \(\fL\)-complete \(\cF\)-category \(\bC\) and a map of \(\fL\)-sketches \(m : \cC \to \bC\), such that for
  any \(\fL\)-complete \(\cF\)-category \(\bD\), restriction along \(m\) is an equivalence of \(\cF\)-categories
  \[m^* : \bMod_{w}(\bC,\bD) \simeq \bMod_{w}(\cC,\bD).\]
\end{theorem}
\begin{proof}
  The proof is the same for \Cref{thm:completion of sketches}, except in showing that \(m^*\) is \(\cF\)-fully
  faithful, so we treat only that part. To deal with size issues, we can use the same `trick' as in
  \Cref{thm:completion of sketches}, and so we will elide those details here.

  Let \(F,G \in \bMod_{w}(\bC,\bD)\) be given. We must show that
  \[m^* : \bFun_{w}(\bC,\bD)(F,G) \to [C,\bD](Fm, Gm)\]
  is an isomorphism in \(\cF\). Since the action on objects is determined by the action on identity morphisms,
  it suffices to show that for every modification \(f : \phi \to \psi : Fm \to Gm\) there exists a unique
  modification \(\bar f : \bar \phi \to \bar \psi : F \to G\) satisfying \(f m = f\), and that whenever
  \(\phi\) and \(\psi\) are tight, then so are \(\bar \phi\) and \(\bar \psi\).

  Let \(G_\lambda\) denote the loose 2-globe
  \[\begin{codi}
    \obj {0 & 1 \\};
    \mor:[bend left=3em] 0 s:≈> 1 t:<≈ 0;
    \mor s \alpha:-2> t;
  \end{codi} \]
  and \(G_\tau\) the tight 2-globe
  \[\begin{codi}
    \obj {0 & 1 \\};
    \mor:[bend left=3em] 0 s:-> 1 t:<- 0;
    \mor s \alpha:-2> t;
  \end{codi}\]
  There are evident inclusion \(\cF\)-functors \(2 = \set{0,1} \xhookrightarrow{i_2^{G_\lambda}} G_\lambda
  \xhookrightarrow{i_{G_\lambda}^{G_\tau}} G_\tau\), with \(2\) taken as the discrete \(\cF\)-category on
  two objects \(0,1\). Note that an \(\cF\)-functor \(C \to \bFun_{w}(G_\lambda, \bD)\) corresponds exactly to
  a modification of loose \(w\)-natural transformations \(f : \phi \To \psi : P \loose Q\) for some
  \(P, Q\). In particular, given a modification \(f : \phi \to \psi : Fm \loose Gm\), we have an induced
  \(\cF\)-functor \(f : C \to \bFun_{w}(G_\lambda, \bD)\) fitting into a commutative square
  \[\begin{codi}[tetragonal=base 8em height 4.5em]
    \obj {C & |(G bD)| \bFun_{w}(G_\lambda, \bD) \\ \bC & |(2 bD)| \bFun_{w}(2, \bD) \\};
    \mor C f:-> (G bD) {{\bFun_{w}(i_2^{G_\lambda}, \bD)}}:-> (2  bD);
    \mor[swap] C m:-> bC {{(F,G)}}:-> (2  bD);
    \mor bC \exists!\bar f:->,dashed (G bD);
  \end{codi}\]
  Note since \(\fL\) is \(w\)-lifting, we have by \Cref{lem:enhanced forget preserves limits} that
  \(\bFun_w(A,\bD)\) is \(\fL\)-complete, and thus may be regarded as an \(\fL\)-theory, i.e. and
  \(\fL\)-sketch in which the marked cones are precisely the limit cones for \(\fL\)-weighted diagrams.

  Since \(W\) was assumed to be \(w\)-lifting and the restriction on the right is the identity on objects,
  we have a unique lift \(\bar f\), corresponding to an modification \(\bar f : \bar \phi \to \bar \psi :
  F \loose G\) such that \(\bar f m = f\), as desired.

  If \(f\) was further assumed to have tight domain and codomain, we have a commuting diagram of the form
  \[\begin{codi}[tetragonal=base 8em height 4.5em]
    \obj {C & |(G_t bD)| \bFun_{w}(G_\tau, \bD) \\ 
            & |(G_l bD)| \bFun_{w}(G_\lambda, \bD) \\
    \bC & |(2 bD)| \bFun_{w}(2, \bD) \\};
    \mor C f':-> (G_t bD) {{\bFun_{w}(i_{G_\lambda}^{G_\tau}, \bD)}}:-> (G_l bD) {{\bFun_{w}(i_2^{G_\lambda},
    \bD)}}:-> (2  bD);
    \mor[swap] C m:-> bC {{(F,G)}}:-> (2  bD);
    \mor bC \exists!\bar f':->,dashed (G_t bD);
    \mor[mid] bC \exists!\bar f:->,dashed (G_l bD);
  \end{codi} \]
  where \(f = \bFun_{w}(i_{G_\lambda}^{G_\tau},\bD) \circ f'\). Here \(\bar f\) is the map induced as
  earlier and \(\bar f'\) is the map which exists by the composite on the right lifting limits.
  In particular, \(\bar f'\) corresponds to a modification between tight maps, as desired.
\end{proof}

Of course, for this theorem to be useful, we need to have some interesting examples of \(w\)-lifting weights
and categorical structures which can be modeled using them. A particularly simple case is when all 1-cells
in the indexing \(\cF\)-category and weight are tight, as then everything becomes strict.
\begin{proposition}\label{prop:tight weights are lifting}
  Suppose \(\bS\) is a chordate \(\cF\)-category and \(W : \bS \to \bF\) has the property that all objects in
  \(W(s)\) are tight for each \(s \in \bS\). Then \(W\) is \(w\)-lifting for every level of strictness \(w\).
\end{proposition}
\begin{proof}
  We show that every cone \(\gamma : W \To \bFun_{w}(\bA,\bD)(c, D)\) factors as \(i_*\gamma'\) for some
  \(\gamma' : W \To [\bA,\bD](c,D')\), where \(i\) is the inclusion \([\bA,\bD] \hookrightarrow
  \bFun_{w}(\bA,\bD)\).
  To see this, first note that since \(\bS\) is chordate, we have that all 1-cells \(Df : Ds \to Dt\) are
  tight and strict for all maps \(f : s \to t \in \bS\). Therefore \(D = i \circ D'\) for \(D' : \bS \to
  [\bA,\bD]\) given the same as \(D\). Furthermore, since every object of \(W(s)\) is tight for every
  \(s \in \bS\), we have that \(\gamma_s : W(s) \to \bFun_{w}(\bA,\bD)(c,D(s))\), being a tight map  in
  \(\bF\), must send every object of \(W(s)\) to a tight object in \(\bFun_{w}(\bA,\bD)(c,D(s))\). But that
  is exactly a tight \(\cF\)-natural transformation \(c \to D(s)\). In other words, we have that
  \[\gamma_s = i_{c,D(s)} \circ \gamma'_s : W(s) \to [\bA,\bD](c,D(s)) \to \bFun_{w}(c,D(s)),\]
  which gives us that \(\gamma = i_* \gamma'\), as desired.

  Then, to lift pointwise limiting cones along \(\bFun_{w}(\bA,\bD) \to \bFun_{w}(\Ob(\bA),\bD)\), we thus
  simply need to lift limits along \([\bA,\bD] \to [\Ob(\bA),\bD]\), which we already know how to do by
  \Cref{lem:pointwise limit lifts}.
\end{proof}
\begin{remark}
  In \cite{lack2012a}, limits weighted by weights of this form are called \emph{tight limits}. This further
  motivates calling these weights themselves tight.
\end{remark}

Many common categorical structures can in fact be modelled using only these tight weights. We give two examples
below: categories with terminal objects, and monoidal categories.

\begin{example}[Categories with a terminal object]\label{ex:category with terminal object}
  Consider the \(\cF\)-sketch \(\cT\) with underlying \(\cF\)-category given by
  \[\begin{codi}
    \obj {1 & A\\};
    \mor 1 t:[≈>,bend left=3em] A;
    \mor A !:[->,bend left=3em] 1;
    \mor ! [-|,shorten=0.6em] t;
  \end{codi}\]
  with only one marked cone, being a marked cone over the empty diagram with apex \(1\), so that \(1\) is
  interpreted as a terminal object in models. A model of \(\cT\) in \(\Cat^+\)---the \(\cF\)-category of
  categories, functors, and 2-natural transformations with all morphisms tight---is then precisely a category
  \(A\) equipped with a right adjoint to the map \(A \to \bone\), i.e. a category with a (designated) terminal
  object. Furthermore, a loose pseudonatural transformation of models need only preserve the terminal object
  up to isomorphism, as opposed to a strict natural transformation, which must preserve it strictly.

  The only limits used in this sketch are finite products (i.e. the empty product), so we can consider \(\cT\)
  as a finite product sketch. \Cref{thm:completion of sketches} thus gives us an \(\cF\)-category \(\bT\) with
  all finite products such that a finite product preserving \(\bT \to \Cat^+\) is equivalent to a category
  with a terminal object. \Cref{thm:enhanced completion} and \Cref{prop:tight weights are lifting} furthermore
  tells us that loose pseudonatural transformation between such functors correspond to functors preserving
  terminal objects up to isomorphism.
\end{example}

\begin{example}[{Pseudomonoids (\cite[Ex. 5.12]{arkor2024}}]
  \Cite[§5]{arkor2024} provides a plethora of examples of tight \(\cF\)-sketches. Among these is a sketch
  for \(\cM\) of pseudomonoids (\cite[Ex. 5.12]{arkor2024}), whose models in \(\Cat^+\) are precisely
  monoidal categories and pseudo-homomorphisms are strong monoidal functors. Looking at the definition
  of \(\cM\), we see that all cones are finite product cones, so that \(\cM\) is a finite product
  \(\cF\)-sketch. \Cref{thm:completion of sketches} thus tells us that there exists a finite product
  \(\cF\)-theory \(\bM\) such that finite product preserving functors \(\bM\) to \(\Cat^+\) are equivalent
  to monoidal categories. Furthermore, \Cref{thm:enhanced completion} (together with \Cref{prop:tight weights
  are lifting}) tells us that the \(\cF\)-category of monoidal categories and strong (resp. lax, colax) monoidal
  functors with tight morphisms strictly monoidal is equivalent to the \(\cF\)-category of finite product
  preserving \(\cF\)-functors \(\bM \to \cF\) and loose pseudo (resp. lax, colax) natural transformations.
\end{example}

In a sense, tight weights are \(w\)-lifting simply because they are entirely strict. This begs the question
of whether there are non-tight weights which are \(w\)-lifting for some non-strict \(w\). We show that
\emph{domain-tight} comma objects, as will be formally defined below, are \(w\)-lifting for \(w\) being
strict, pseudo, and lax. Dually we find that \emph{codomain-tight} comma objects are \(w\)-lifting for
\(w\) being strict, pseudo, and colax. 

\begin{definition}
  A \emph{domain-tight} comma object is a limit weighted by the weight
  \[\begin{codi}[tetragonal=base 5em height 4.5em]
    \obj {& 0 \\ 1 & 2 \\};

    \obj[] at (3,0) {& |(b11)| \bone_\tau \\ |(b12)| \bone_\tau & |(two)| \set{\dot 0 \to 1}\\};
    \mor 0 s:-> 2 t:<≈ 1;
    \mor b11 0:-> two 1:<≈ b12;

    \draw[|->] (1,0) -- node[above=1mm]{\(W\)} (2,0);
  \end{codi}\]
  where we use an overhead dot \(\dot{(\mhyphen)}\) to denote that an object is tight.

  Dually, a \emph{codomain-tight} comma object is a limit weighted by
  \[\begin{codi}[tetragonal=base 5em height 4.5em]
    \obj {& 0 \\ 1 & 2 \\};

    \obj[] at (3,0) {& |(b11)| \bone_\tau \\ |(b12)| \bone_\tau & |(two)| \set{0 \to \dot 1}\\};
    \mor 0 s:≈> 2 t:<- 1;
    \mor b11 0:≈> two 1:<- b12;

    \draw[|->] (1,0) -- node[above=1mm]{\(W\)} (2,0);
  \end{codi}\]
\end{definition}
\begin{remark}
  To give a clearer picture of what a cone over this weight looks like, consider an \(\cF\)-category \(\bA\)
  with a span \(A \xto{f} C \xesool{g} B\). A domain-tight comma-cone over this span is a diagram
  \[\begin{codi}
    \obj {X & A \\ B & C \\};
    \mor X p:≈> A f:-> C;
    \mor[swap] X q:≈> B g:≈> C;
    \mor A \gamma:-2> B;
  \end{codi}\]
  In a limiting cone the 1-cells \(p,q\) are must furthermore be tight, and the universal property ensures that
  a map into the limiting cone is tight if and only if composing with the projections yield tight morphisms.
\end{remark}

\begin{proposition}\label{prop:comma weights lifting}
  Let \(W : \bS \to \bF\) be the weight for domain-tight comma objects as above. Then \(W\) is \(w\)-lifting
  for \(w \in \set{s,p,l}\).

  Dually, the weight for \emph{codomain}-tight comma objects is \((s,w)\)-lifting for \(w \in \set{s,p,c}\).
\end{proposition}
\begin{proof}
  We prove it for domain-tight comma objects in the case where \(w = l\), as the other cases are analogous.
  Note that this proof, for domain-tight comma objects, does not apply to loose colax transformations, as
  we make essential use of pasting of 2-cells that would not exist in the colax case.

  Let \(D : \bS \to \bB\) be a diagram and \(\lambda : W \To \bFun_{s,w}(\Ob(\bA),\bB)(L,rD)\) a pointwise
  limiting cone, where \(r : \bFun_{s,w}(\bA,\bB) \to \bFun_{s,w}(\Ob(\bA),\bB) = [\Ob(\bA),\bB]\) is
  restriction along the inclusion \(\Ob(\bA) \to \bA\).

  To ease the notation, we will write the components of \(D\) as a cospan \(f : X \to Z \esool Y : g\) and
  the components of \(\lambda\) as in the following diagram.
  \[\begin{codi}
    \obj {L & X \\ Y & Z \\};
    \mor L p:-> X f:-> Z;
    \mor[swap] L q:-> Y g:≈> Z;
    \mor X \lambda:-2> Y;
  \end{codi}\]
  Note that we leave the restriction \(\bFun_l(\bA,\bB) \to [\Ob(\bA),\bB]\) implicit, as it simply forgets
  the actions of the \(\cF\)-functors on morphisms and the lax naturality cells on the loose transformations
  between such \(\cF\)-functors.

  To lift \(\lambda\), we first need to extend \(L\) to an \(\cF\)-functor \(\bA \to \bB\) such that \(p,q\)
  are \(\cF\)-natural transformations and \(\lambda : fp \To gq\) is a modification. Note that the latter
  requires that for every 1-cell \(u : a \loose b \in \bA\), the equation
  \[\vcenter{\hbox{\begin{codi}[hexagonal=vertical side 4.5em angle 60]
        \obj {La & Xa & Za \\ Lb & Ya & Zb \\ & Yb & \\};
        \mor[swap] La Lu:≈> Lb q_b:-> Yb g_b:≈> Zb;
        \mor La p_a:-> Xa f_a:-> Za Zu:≈> Zb;
        \mor La q_a:-> Ya g_a:≈> Za;
        \mor[swap] Xa \lambda_a:[-2>,shorten=6pt] Ya Yu:≈> Yb;
        \mor Lb [equals,shorten=6pt] Ya;
        \mor Za g_r:[-2>,shorten=12pt] Yb;
  \end{codi}}} =
  \vcenter{\hbox{\begin{codi}[hexagonal=vertical side 4.5em angle 60]
        \obj {La & Xa & Za \\ Lb & Xb & Zb \\ & Yb & \\};
        \mor[swap] La Lu:≈> Lb q_b:-> Yb g_b:≈> Zb;
        \mor La p_a:-> Xa f_a:-> Za Zu:≈> Zb;
        \mor Lb p_b:-> Xb f_b:-> Zb;
        \mor Xa Xu:≈> Xb \lambda_b:[-2>,shorten=6pt] Yb;
        \mor La [equals,shorten=6pt] Xb;
        \mor Za [equals,shorten=6pt] Xb;
  \end{codi}}}\]
  holds. In particular, we find that
  \[\vcenter{\hbox{\begin{codi}[hexagonal=vertical side 4.5em angle 60]
        \obj {Ya & La & Xa \\ Yb & Lb & Xb \\ & Zb & \\};
        \mor[swap] La q_a:-> Ya Yu:≈> Yb g_b:≈> Zb;
        \mor La p_a:-> Xa Xu:≈> Xb f_b:-> Zb;
        \mor La Lu:≈> Lb;
        \mor Yb q_b:<- Lb p_b:-> Xb;
        \mor[swap] Xb \lambda_b:[-2>,shorten=12pt] Yb;
        \mor Ya [equals,shorten=6pt] Lb;
        \mor Xa [equals,shorten=6pt] Lb;
  \end{codi}}} =
  \vcenter{\hbox{\begin{codi}[hexagonal=vertical side 4.5em angle 60]
        \obj {Ya & La & Xa \\ Yb & Za & Xb \\ & Zb & \\};
        \mor[swap] La q_a:-> Ya Yu:≈> Yb g_b:≈> Zb;
        \mor La p_a:-> Xa Xu:≈> Xb f_b:-> Zb;
        \mor Za Zu:≈> Zb;
        \mor[swap] Ya g_a:≈> Za f_a:<- Xa;
        \mor[swap] Xa \lambda_a:[-2>,shorten=12pt] Ya;
        \mor Za g_r:-2> Yb;
        \mor Za [equals,shorten=6pt] Xb;
  \end{codi}}}\]
  whereby the universal property of \(Lb\) being a tight comma object uniquely determines \(Lu\). Furthermore,
  if \(r\) is tight, then \(Xu\), \(Yu\), and \(Zu\) are tight and \(g_r\) is the identity. This implies that
  \(Lu\) is tight as well since limits in \(\cF\)-categories detect tightness.

  A similar argument, using that \(p,q\) must become tight \(\cF\)-natural transformations, shows that the action
  of (the extension of) \(L\) on 2-cells is uniquely determined as well, which means that the cone \(\lambda\)
  has a unique lift from \([\Ob(\bA),\bB]\) to \(\bFun_l(\bA,\bB)\). Furthermore, to verify the universal
  properties, it suffices to compute the maps in \([\Ob(\bA),\bB]\) and show that they lift uniquely, which
  again follows from the fact that \(L\) is pointwise a domain-tight comma object.

  In conclusion, any domain-tight comma object in \([\Ob(\bA),\bB]\) over a cospan living in \(\bFun_l(\bA,
  \bB)\) lifts uniquely to a domain-tight comma object, so the weight for domain-tight comma objects is
  \((s,l)\)-lifting.
\end{proof}

While the 2-category of regular categories and regular functors is not the 2-category of models for a
\(\Cat\)-enriched sketch, as the morphisms between models are too strict, regular categories themselves
in fact be constructed using only (finite) 2-limits, as is shown in \cite[§6.5]{bourke2021a}. The inadequacy
of \(\Cat\)-enriched sketches also means that \emph{tight} limits are not sufficient to recover the
2-category of regular categories as the (loose) 2-category of models of an \(\cF\)-sketch, but
\cite[Example 8.30]{arkor2024} shows that (finite) tight limits and \emph{codomain-tight comma objects}
are in fact sufficient:
\begin{example}[{Regular categories \cite[Ex. 8.30]{arkor2024}}]
  Recall that a regular category is a finitely complete category with coequalisers of kernel pairs in which
  regular epimorphisms are stable under pullback. Using the general approach of
  \Cref{ex:category with terminal object}, one can show that finite tight products are sufficient to model
  finitely complete categories. To model coequalisers of kernel pairs, we follow \cite{bourke2021a,arkor2024}
  in using comma objects to construct relative adjunctions. Namely, consider a diagram in \(\Cat\) as on the left
  \[\vcenter{\hbox{\begin{codi}
        \obj {& X \\ |(Xarr)| X^{\bullet \to \bullet} & |(Xparr)| X^{\bullet \rightrightarrows \bullet} \\};
        \mor[swap] Xarr kp_X:-> Xparr;
        \mor Xarr coeq_X:->,dashed X \Delta_X:-> Xparr;
  \end{codi}}}
  \vcenter{\hbox{\begin{codi}[tetragonal=base 6em height 4.5em]
        \obj {|(kpd)| kp_X \downarrow \Delta_X & X \\
        |(Xarr)| X^{\bullet \to \bullet} & |(Xparr)| X^{\bullet \rightrightarrows \bullet} \\};
        \mor[swap] Xarr kp_X:-> Xparr;
        \mor X \Delta_X:-> Xparr;
        \mor kpd \pi_X:-> X;
        \mor kpd ["{{\pi_{X^{\bullet \to \bullet}}}}",name=p]:-> Xarr;
        \mor Xarr coeq_X':[->,bend left=4em] kpd;
        \mor coeq_X' [-|,shorten=3pt] p;
  \end{codi}}}
\]
  where \(X\) is a finitely complete category and \(kp_X\) takes an arrow in \(X\) to its kernel pair. Then
  \(X\) has coequalisers of the kernel-pairs precisely when \(\Delta_X\) has a \(kp_X\)-relative left adjoint
  \(coeq_X\). While relative left adjoints cannot generally be modelled in terms of finite 2-limits, they can
  in \(\Cat\) equivalently be stated as left adjoints to the projections from comma categories, as in the diagram
  above on the right.

  The condition that regular epimorphims are stable under pullback can be similarly modelled, as shown in
  \cite[§6.5]{bourke2021a}. This means that we can define a \(\Cat\)-enriched sketch whose models in \(\Cat\)
  are regular categories, but whose morphisms of models preserve limits and coequalisers of kernel pairs
  strictly. To capture the correct morphisms, we follow \cite[Ex. 8.30]{arkor2024}, and make \(kp_X\) and
  \(coeq_X'\) loose, as in:
  \[
    \vcenter{\hbox{\begin{codi}[tetragonal=base 6em height 4.5em]
          \obj {|(kpd)| kp_X \downarrow \Delta_X & X \\
          |(Xarr)| X^{\bullet \to \bullet} & |(Xparr)| X^{\bullet \rightrightarrows \bullet} \\};
          \mor[swap] Xarr kp_X:≈> Xparr;
          \mor X \Delta_X:-> Xparr;
          \mor kpd \pi_X:-> X;
          \mor kpd ["{{\pi_{X^{\bullet \to \bullet}}}}",name=p]:-> Xarr;
          \mor Xarr coeq_X':[≈>,bend left=4em] kpd;
          \mor coeq_X' [-|,shorten=3pt] p;
    \end{codi}}}
  \]
  This is precisely where we require codomain-tight comma objects: The comma object we form has the domain
  morphism loose, and so cannot be a tight comma object. Note that in \cite[Ex. 8.30]{arkor2024}, the map
  \(\Delta_X\) is also taken to be loose, but as noted there, it will necessarily be interpreted as a tight
  morphism in  any model, and having it tight means we can make stronger claims about the completion of the
  enhanced 2-sketch for regular categories.

  Putting everything together, we have an \(\cF\)-sketch \(\cR\) whose 2-category of models in \(\Cat^+\)
  is precisely the 2-category of regular categories. \Cref{thm:completion of sketches} thus gives us an
  \(\cF\)-category \(\bR\) with finite tight limits and codomain-tight comma objects, such that
  \(\cF\)-functors \(\bR \to \Cat^+\) preserving said limits correspond precisely to regular categories.
  Then we can apply \Cref{thm:enhanced completion} using \Cref{prop:tight weights are lifting,prop:comma
  weights lifting} to conclude that loose pseudo-natural transformations between such \(\cF\)-functors
  \(\bR \to \Cat^+\) precisely correspond to regular functors.
\end{example}

\printbibliography

\end{document}